%% file: main.tex
\documentclass[11pt]{article}

\usepackage[margin=1in]{geometry}
\usepackage{amsmath,amssymb,amsthm,mathtools}
\usepackage{algorithm}
\usepackage{algpseudocode}
\usepackage{enumitem}
\usepackage{booktabs,tabularx,mathrsfs}
\allowdisplaybreaks[1]
\usepackage{xcolor}
\usepackage{graphicx}
\usepackage{microtype}
\usepackage{needspace}
\usepackage[numbers,sort&compress]{natbib}
\usepackage{xurl}
\usepackage{hyperref}
\usepackage[nameinlink,capitalize,noabbrev]{cleveref}

\input{macros}

\title{The Price of Adaptivity for Trust Region Methods in Nonconvex Optimization}
\author{%
  Yuntian Jiang\thanks{School of Information Management and Engineering,
    Shanghai University of Finance and Economics, China.
    Email: \href{mailto:yuntianjiang07@gmail.com}{\nolinkurl{yuntianjiang07@gmail.com}}.}
  \and
  Naoki Marumo\thanks{Department of Mathematical Informatics,
    Graduate School of Information Science and Technology,
    The University of Tokyo, Japan.
    Email: \href{mailto:marumo.naoki@gmail.com}{\nolinkurl{marumo.naoki@gmail.com}}.}
  \and
  Bo Jiang\thanks{School of Information Management and Engineering,
    Shanghai University of Finance and Economics, China.
    Email: \href{mailto:isyebojiang@gmail.com}{\nolinkurl{isyebojiang@gmail.com}}.}
  \and
  Akiko Takeda\thanks{Department of Mathematical Informatics,
    Graduate School of Information Science and Technology,
    The University of Tokyo, Japan, and Center
for Advanced Intelligence Project, RIKEN, Tokyo, Japan.
    Email: \href{mailto:takeda@mist.i.u-tokyo.ac.jp}{\nolinkurl{takeda@mist.i.u-tokyo.ac.jp}}.}
}

\date{December 4, 2026}

\begin{document}
\maketitle

\begin{abstract}
\input{sections/abstract}
\end{abstract}

\input{sections/content}

\section*{Acknowledgments}
Naoki Marumo was supported by JSPS KAKENHI Grant Number JP24K23853.
Bo Jiang was supported by the National Natural Science Foundation of China
(Grant Nos. 72394360 and 72394364).
Akiko Takeda was supported by JSPS KAKENHI (Grant No. JP23K28041) and JST CREST
(Grant Nos. JPMJCR24Q2 and JPMJCR26Q2).

\begingroup
\small
\setlength{\bibsep}{2pt}
\interlinepenalty=10000
\urlstyle{same}
\bibliographystyle{plainnat}
\bibliography{references}
\endgroup

\clearpage
\appendix
\numberwithin{equation}{section}

\input{appendices/content}

\end{document}

%% file: macros.tex
\hypersetup{
  colorlinks=true,
  linkcolor=blue!55!black,
  citecolor=blue!55!black,
  urlcolor=blue!55!black,
  pdftitle={The Price of Adaptivity for Trust Region Methods}
}

\makeatletter
\@ifclassloaded{informs4}{%
  \theoremstyle{TH}
  \newtheorem{theorem}{Theorem}[section]
  \newcommand{\mor@newtheorem}[2]{%
    \newaliascnt{#1}{theorem}%
    \newtheorem{#1}[#1]{#2}%
    \aliascntresetthe{#1}%
  }
  \mor@newtheorem{lemma}{Lemma}
  \mor@newtheorem{proposition}{Proposition}
  \mor@newtheorem{corollary}{Corollary}
  \mor@newtheorem{definition}{Definition}
  \mor@newtheorem{remark}{Remark}
  \newenvironment{remark*}
    {\Trivlist\item[\hspace*{1em}\hskip\labelsep
      \normalfont\TheoremHeaderFont Remark.]\TheoremTextFont\ignorespaces}
    {\endTrivlist}
}{%
  \theoremstyle{plain}
  \newtheorem{theorem}{Theorem}[section]
  \newtheorem{lemma}[theorem]{Lemma}
  \newtheorem{proposition}[theorem]{Proposition}
  \newtheorem{corollary}[theorem]{Corollary}
  \newtheorem{definition}[theorem]{Definition}
  \newtheorem{remark}[theorem]{Remark}
  \newtheorem*{remark*}{Remark}
}
\makeatother

\newcommand{\R}{\mathbb{R}}
\newcommand{\N}{\mathbb{N}}
\newcommand{\Clb}{C^\infty_{\mathrm{lb}}}
\newcommand{\cF}{\mathcal{F}}
\newcommand{\cA}{\mathcal{A}}
\newcommand{\cM}{\mathfrak{M}}
\newcommand{\TR}{\mathsf{TR}}
\newcommand{\ASBTR}{\mathcal{A}_{\mathrm{SBTR}}}
\newcommand{\ARO}{\mathcal{A}_{\mathrm{RO}}}
\newcommand{\Atwo}{\mathcal{A}_2}
\newcommand{\PoA}{\operatorname{PoA}}
\newcommand{\pred}{\operatorname{pred}}
\newcommand{\ared}{\operatorname{ared}}
\newcommand{\eps}{\epsilon}
\newcommand{\norm}[1]{\left\lVert #1\right\rVert}
\newcommand{\ceil}[1]{\left\lceil #1\right\rceil}
\newcommand{\floor}[1]{\left\lfloor #1\right\rfloor}

%% file: sections/abstract.tex
For finding stationary points of nonconvex functions with Lipschitz-continuous Hessians, a fixed-radius trust-region (TR) method attains the optimal worst-case complexity when its radius is chosen using the Hessian Lipschitz constant and the target tolerance. In contrast, conventional TR methods adjust their radii based on the ratio of actual to predicted reduction, without requiring these parameters. We investigate whether such conventional adaptive  radius-update mechanisms can retain the optimal complexity. To identify which features may incur additional price of  adaptivity, we consider two broad classes of TR methods that generalize conventional radius-update rules in complementary ways. The first retains the usual requirement on radius updates after highly successful steps, while the second restricts radius updates to depend only on the history of actual-to-predicted reduction ratios.

We establish matching upper and lower bounds on the price of adaptivity for both classes. When the target tolerance is known, the first class incurs a square-root penalty in the uncertainty ratio for the Hessian Lipschitz constant, whereas the second incurs a logarithmic penalty in the uncertainty ratios. Not knowing the target tolerance can further increase these penalties. Our results identify two distinct obstacles to consistent adaptivity in conventional TR methods and demonstrate the theoretical significance of modifying their radius-update mechanisms.

%% file: sections/content.tex
\input{sections/introduction}
\input{sections/preliminaries}
\input{sections/algorithm_classes}

\input{sections/gtr_adaptivity}

\input{sections/ratio_adaptivity}
\input{sections/conclusion}

\input{sections/ai_usage}

%% file: sections/introduction.tex
\section{Introduction}
\label{sec:introduction}
Trust-region methods (e.g. \cite{conn2000trust}) use a local quadratic model to
minimize a smooth, possibly nonconvex objective $f:\R^d\to\R$.
At iteration $k$, the exact trust region method forms the quadratic model and
chooses a trial step within a ball of radius $\Delta_k$:
\begin{equation}
\begin{aligned}
 m_k(s)&:=f(x_k)+\nabla f(x_k)^\top s
                +\tfrac{1}{2}s^\top\nabla^2f(x_k)s,\\
 s_k&\in\arg\min_{\|s\|\leq\Delta_k}m_k(s).
\end{aligned}
\label{eq:tr-subproblem}
\end{equation}
The quality of the quadratic model is assessed through the ratio of actual to predicted reduction: 
\begin{equation}
 \ared_k:=f(x_k)-f(x_k+s_k),\qquad \pred_k:=m_k(0)-m_k(s_k)\qquad \rho_k:=\frac{\ared_k}{\pred_k}.
\label{eq:ratio}
\end{equation}
Conventional TR methods use it to decide whether to accept the trial point $x_k+s_k$ and how to
choose the next radius. An attractive feature of these methods is that they can be implemented without prior knowledge of problem parameters, such as smoothness constants.

We consider functions $f$ that are bounded below, have an
$M$-Lipschitz continuous Hessian, and satisfy
$f(x_0)-\inf f\leq D$.
We seek an $\eps$-stationary point, meaning a point $x$ with
$\|\nabla f(x)\|\leq\eps$.
For this class of functions, \citet{carmon2020lower} prove that
any second-order method requires $\Omega(D\sqrt{M}\eps^{-3/2})$
oracle queries in the worst case.
This lower bound is matched by a simple fixed-radius TR method that achieves $O(D\sqrt{M}\eps^{-3/2})$ complexity 
by choosing $\Delta_k=\frac{1}{2}\sqrt{\eps/M}$ \cite[Section~8.7]{luenberger2021linear}. 
As pointed out by \citet[Section~2.5]{curtis2018concise}, this radius choice requires prior knowledge of both $M$ and $\eps$, whereas conventional TR methods adjust their radii without requiring these quantities. Recent studies have shown that optimal leading-order complexity can be achieved without knowing problem parameters, using modified trust-region methods \cite{hamad2022consistently} or cubic-regularized Newton methods \cite{fang2026parameter}. This motivates us to investigate whether conventional TR radius-update rules impose an unavoidable cost of adapting to unknown problem parameters.

We study the cost of adaptivity when only the ranges of parameters $D\in[D_-,D_+]$ and $M\in[M_-,M_+]$ are known, where $D$ bounds the initial suboptimality gap and $M$ is a Hessian Lipschitz constant. To quantify the cost of adapting to these unknown parameters, we use the price of adaptivity (PoA) introduced by \citet{carmon2026price}. As they illustrated, the PoA compares the worst-case complexity of an algorithm that does not know $D$ and $M$ with the optimal worst-case complexity achievable when they are known. We investigate how PoA depends on the uncertainty ratios $\kappa_D:=D_+/D_-$ and $\kappa_M:=M_+/M_-$, as well as the additional cost of not knowing the target tolerance $\eps$.

To identify which features of conventional TR methods limit adaptivity, we introduce two complementary classes of TR methods, each generalizing a different aspect of conventional TR radius-update rules.
\begin{itemize}
\item {\bf Step-bound trust region methods $\ASBTR$} focus on how the radius responds to a highly successful step: when $\rho_k\geq1$, the trial step must be accepted and the next radius must satisfy $\Delta_{k+1}\geq\|s_k\|$. This condition allows the radius to decrease, but not below the length of the accepted step. The radius-update policy may otherwise use any available information (see \Cref{def:step-bound-tr}).
\item {\bf Ratio-only trust region methods $\mathcal{A}_{\mathrm{RO}}$} focus on the information used to update the radius: it allows arbitrary positive radius changes but restricts the radius updates to use only the reduction ratios among the information obtained during the iterations, i.e., $\Delta_{k+1}=\Phi_{k+1}(\rho_0,\ldots,\rho_k)$ (see \Cref{def:ratio-only}).
\end{itemize}
Both classes require acceptance when $\rho_k\geq1$ and contain a conventional TR scheme, but neither class contains the other (\Cref{sec:class-comparison}). These two classes allow us to investigate separately how the radius-update rule and the information used for radius updates affect adaptivity.

\subsection{Our contribution}
We establish sharp bounds on the price of adaptivity for the two classes of TR methods introduced above. Our results are summarized in \Cref{tab:main-results}.

\begin{table}[tb]
\centering
\small
\setlength{\tabcolsep}{3pt}
\renewcommand{\arraystretch}{1.35}
\caption{PoA bounds for the two exact trust-region classes. The lower- and upper-bound columns assume a known
target and hold in the tolerance ranges of the cited theorems.
The last column gives the infimum of the asymptotic PoA, i.e., $\limsup_{\eps\downarrow0}\PoA_\eps$,
over fixed algorithms on fixed uncertainty ranges.}
\label{tab:main-results}
\begin{tabularx}{\textwidth}{@{}>{\centering\arraybackslash}p{0.10\textwidth}
*{3}{>{\centering\arraybackslash}X}@{}}
\toprule
Algorithm class & PoA lower bound & PoA upper bound & Unknown-target asymptotic PoA\\
\midrule
$\ASBTR$
& $\Omega(\sqrt{\kappa_M})$\newline
  \Cref{thm:native-separation}
& $O(\sqrt{\kappa_M})$\newline
  $A^{\mathrm{fix}}$ (\Cref{lem:known-upper})
& $+\infty$\newline
  \Cref{cor:target-free-price}\\[4pt]
$\ARO$
& $\Omega(1+\min\{\log\kappa_M,\log\kappa_D\})$\newline
  \Cref{thm:ratio-known-target}
& $O(1+\min\{\log\kappa_M,\log\kappa_D\})$\newline
  $A^{\mathrm{grid}}$ (\Cref{lem:ratio-known-upper})
& $\Theta(1+\log\kappa_M+\log\kappa_D)$\newline
  $A^{\mathrm{cyc}}$ (\Cref{thm:ratio-log-optimal})\\
\bottomrule
\end{tabularx}
\end{table}

\begin{itemize}
\item {\bf Known target tolerance.} When the target tolerance $\eps$ is known, we establish matching lower and upper PoA bounds for both classes (\Cref{thm:native-separation,thm:ratio-known-target}). 
The price for $\ASBTR$ grows as $\Theta(\sqrt{\kappa_M})$, independently of $\kappa_D$. The price for $\ARO$ is $\Theta(1+\min\{\log\kappa_M,\log\kappa_D\})$, showing that restricting radius updates to reduction ratios also incurs an unavoidable cost. 
The matching upper bounds are attained by the fixed-radius method $A^{\mathrm{fix}}$ (\Cref{lem:known-upper}) and the grid radius schedule $A^{\mathrm{grid}}$ (\Cref{lem:ratio-known-upper}), respectively.
\item {\bf Unknown target tolerance.} We also consider the case where a single algorithm must be used for all target tolerances. For the step-bound trust region class, the asymptotic PoA is unbounded even when both both $D,M$ are known  (\Cref{cor:target-free-price}). For the ratio-only trust region class, we establish matching asymptotic PoA bounds, attained by the cyclic radius schedule $A^{\mathrm{cyc}}$ (\Cref{thm:ratio-log-optimal}).
\end{itemize}

As in the hard instances of \citet{cartis2010on,cartis2013an}, every trial in our lower-bound constructions has $\rho_k=1$. Thus, an unavoidable cost of adaptivity can arise even when the quadratic model predicts the actual reduction exactly. The constructions exploit different mechanisms for the two classes, as detailed in \Cref{sec:game,sec:ratio-adaptivity}.
In particular, our lower bounds show that neither class admits consistent adaptivity with a multiplicative constant independent of the uncertainty ranges (\Cref{cor:no-consistent-adaptivity}).

\subsection{Related works}
We review existing complexity results for conventional TR methods and modified trust-region methods, as well as lower bounds for second-order optimization methods. Particular attention is given to the dependence of these bounds on problem parameters and to methods that achieve optimal complexity without prior knowledge of these parameters.

\begin{itemize}
\item
{\bf Upper bounds for conventional TR methods.}
A substantial body of work has established complexity bounds for conventional TR methods. Under  boundedness of the model Hessians, and a sufficient Cauchy-decrease condition, \citet{gratton2008recursive} and \citet{cartis2012complexity} obtain $O(\eps^{-2})$ complexity bounds for finding an $\eps$-stationary point. \citet{rieussec2026survey} provide conditions on radius updates that yield the same rate with bounded model Hessians. \citet{grapiglia2015on,diouane2026complexity,leconte2026complexity}
study TR methods with potentially unbounded Hessian approximations. \citet{diouane2026generalized} analyze conventional TR methods under $(\alpha,L_0,L_1)$-smoothness without prior knowledge of these parameters. For explicit parameter dependence in these generalized settings, see \citet[Theorems~4.6--4.7]{diouane2026generalized} and
\citet[Theorem~4.1]{rieussec2026survey}; we omit it here since these settings are not our main focus.

Under Lipschitz or H\"{o}lder-continuous Hessians, which are closer to our setting, several analyses also yield $O(\eps^{-2})$ bounds with different parameter dependencies. For exact Hessians with norm bounded by $L$ and Lipschitz constant $M$, \citet{cartis2012complexity} obtain a leading bound of $O(D(1+L)\eps^{-2})$, without requiring knowledge of $M$. \citet[Theorem~11]{sirotenko2026on} reviews an $O(D\eps^{-2})$ bound for conventional TR methods with bounded and H\"{o}lder-continuous Hessians. \citet[Theorem~5.7]{rieussec2026structural} obtains a leading bound of $O(D\max\{1,L,M\}\eps^{-2})$, with additional dependence on the radius-update conditions. For comparison, the fixed-radius TR method described by \citet[Section~8.7]{luenberger2021linear} achieves the optimal $O(1+D\sqrt{M}\eps^{-3/2})$ complexity, as further analyzed by \citet{curtis2018concise}. This method, however, requires prior knowledge of $M$ and $\eps$ to choose its radius.

\item {\bf Modified trust-region and parameter-free second-order methods.}
Several modifications of conventional TR methods have been developed to improve their complexity guarantees, particularly the dependence on the target tolerance $\eps$. 
\citet{curtis2017trust,curtis2023worst} develop TRACE, a method with modified acceptance and radius-update rules that achieves $O(D M^{3/2}\eps^{-3/2})$ worst-case complexity. \citet{curtis2021trust} develop a TR Newton-CG method that uses a tolerance-dependent regularizer to the quadratic model and achieves $\tilde{O}(D \max\{M^2,1+2M\}\eps^{-3/2})$ iteration complexity. \citet{jiang2026beyond} achieve $\tilde{O}(D\sqrt{M}\eps^{-3/2})$ complexity by using gradient regularization and modifying the rule of radius update.

Of particular relevance to our work is the further goal of achieving optimal complexity guarantee without knowing the parameters.
\citet{hamad2022consistently,hamad2024simple} introduce the consistently adaptive TR method~(CAT), which modifies the conventional TR reduction ratio $\rho_k$ by incorporating gradient information. CAT achieves an $O(D\sqrt{M}\eps^{-3/2})$ leading complexity term without knowing $M$ or $D$, up to additive initialization and logarithmic terms. The work \citet{sirotenko2026on} extends the complexity guarantees of CAT to more general settings. Beyond TR methods, \citet{fang2026parameter} establish the same sharp leading-order complexity for a parameter-free cubic-regularized Newton method and extend the analysis to generalized smoothness. These results demonstrate that optimal dependence on problem parameters can be achieved without using their values in algorithmic parameter choices.

\item
{\bf Lower bounds for second-order methods.}
\citet{carmon2020lower} prove the worst-case lower bound
$\Omega(D\sqrt{M}\eps^{-3/2})$ for finding an
$\eps$-stationary point with second-order methods.
\citet{cartis2010on,cartis2013an} construct examples in which Newton's method requires nearly $\eps^{-2}$ iterations. These examples also apply to conventional TR methods with sufficiently large fixed initial radii.
\citet{cartis2018worst} establish lower bounds for a broad class of second-order methods on functions with H\"{o}lder-continuous Hessians.

\end{itemize}
While these studies establish complexity guarantees and limitations for TR methods, a simple fixed-radius TR method already attains the optimal worst-case complexity when the Hessian Lipschitz constant and target tolerance are known. This shows that the nearly $\epsilon^{-2}$ behavior exhibited by classical slow-convergence examples is not intrinsic to the trust-region framework. To obtain a finer-grained characterization, we use the price of adaptivity to quantify the gap between the best attainable performance with and without knowledge of the problem parameters.
\subsection{Organization and notation}
\Cref{sec:setup} introduces basic definitions that are used throughout the paper.
\Cref{sec:algorithm} introduces the exact trust-region framework and defines
the step-bound trust region ($\ASBTR$) and ratio-only trust region ($\ARO$) classes.
\Cref{sec:game} studies the price of adaptivity for $\ASBTR$.
\Cref{sec:ratio-adaptivity} studies the price of adaptivity for $\ARO$.
\Cref{sec:cat-adaptivity} concludes the paper and discusses the scope of our conclusion.

Throughout the paper, all unsubscripted vector norms are Euclidean, and matrix norms are the
induced operator norms.  We write $\N=\{1,2,\ldots\}$. We adopt the conventional asymptotic notation $O(\cdot)$,
$\Omega(\cdot)$, and $\Theta(\cdot)$ to hide absolute constants.
We use $\log$ for the natural logarithm.
$\R^d$ denotes $d$-dimensional Euclidean space, and $C^p(\R^d)$
is the class of $p$th order continuous differentiable functions on $\R^d$.
We write $\Clb(\R^d)$ for the class of $f\in C^\infty(\R^d)$ with
$\inf_{x\in\R^d}f(x)>-\infty$, and for such $f$ set
$
D_f:=f(0)-\inf_x f(x).
$
We write $[z]_i$ for the $i$th component of a vector $z$, and $[H]_{ij}$
for the $(i,j)$ entry of a matrix $H$.
For vectors, $\norm{z}_\infty:=\max_i|[z]_i|$.
For functions and their derivatives, we denote
$\norm{\nabla^2g}_{\sup}:=\sup_x\norm{\nabla^2g(x)}$.

\begin{definition}
\label{def:lipschitz-function-class}
Let $d\in\N$ and $f\in C^2(\R^d)$. $f$ is second-order $L_2(f)$-Lipschitz continuous if
$$
\norm{\nabla^2 f(x)-\nabla^2 f(y)}\le L_2(f){\norm{x-y}}.
$$
\end{definition}

%% file: sections/preliminaries.tex
\section{Preliminaries}
\label{sec:setup}
In this section, we recall several definitions from the literature that
provide the basic tools for our analysis.
\subsection{Function class, meta-class and algorithm class}
We first introduce the objective function class we focus on, which is the $p=2$ case of
\citet[Definition~1]{carmon2020lower}, with an optional uniform Hessian bound.
\begin{definition}
\label{def:function-class}
For $D,M>0$ and $L\in\{1,\infty\}$, let
\begin{equation}
\cF(D,M,L):=\bigcup_{d\in\N}
\bigl\{f\in\Clb(\R^d):
D_f\leq D,\ L_2(f)\leq M,\ \norm{\nabla^2 f}_{\sup}\leq L\bigr\}
\label{eq:function-class}
\end{equation}
be the class of infinitely smooth functions with $M$-Lipschitz Hessian and bounded initial suboptimality gap.
$L=1$ imposes a
common unit Hessian-norm bound, while $L=\infty$ means no such bound is imposed.
\end{definition}
We remark that,
since $D$ and $M$ are upper bounds, one objective may belong to several
classes. In the analysis, we will specify
which class the function is taken from and compare the algorithm's performance with the optimal complexity of that class.

The unknown parameters $D$ and $M$ lie in the following known uncertainty ranges, with uncertainty ratios:
\begin{equation}
 \mathcal{V}=[D_-,D_+]\subseteq (0,\infty), \ \kappa_D=D_+/D_-, \qquad \mathcal{W}=[M_-,M_+]\subseteq (0,\infty), \ \kappa_M=M_+/M_-.
\label{eq:uncertainty-ranges}
\end{equation}
To describe uncertainty in $D$ and $M$, we collect the corresponding
function classes into the following meta-class:
\begin{equation}
 \cM(\mathcal{V},\mathcal{W},L)
 :=\{\cF(D,M,L):D\in\mathcal{V},\ M\in\mathcal{W}\}.
\label{eq:bounded-meta-class}
\end{equation}

Next, we introduce the definition of algorithm class. We use a deterministic second-order oracle model of
\citet[Section~2.2]{carmon2020lower}, within the classical information-based complexity framework of \citet{nemirovskij1983problem}. 
Trust-region algorithms form the subclass
introduced in \Cref{sec:algorithm}. Without loss of generality, we assume the initial point $x_0=0$.

\begin{definition}
\label{def:second-order-algorithms}
For $f:\R^d\to\R$, at query point $x\in \R^d$, the second-order oracle returns
$$
\mathcal{O}_f(x):=\bigl(f(x),\nabla f(x),\nabla^2f(x)\bigr).
$$
For each dimension $d\in\N$, a deterministic second-order algorithm $A$ is specified by a sequence of maps $\Phi_t$ generating queries
\begin{equation}
z_0=0,\qquad
z_t=\Phi_t\bigl(\mathcal{O}_f(z_0),\ldots,
                         \mathcal{O}_f(z_{t-1})\bigr),\qquad t\geq1.
\label{eq:second-order-algorithm}
\end{equation}
The maps are fixed independently of the objective. 
We denote the class of all deterministic second-order algorithms by $\Atwo$.
\end{definition}

For a given objective $f$, write $A[f]:=(z_t)_{t\geq0}$ for its ordered
query sequence and $A[f]_t:=z_t$ for its $t$th entry, indexed from zero.
Finite executions are extended by repeating their final query. 
\subsection{Query complexity measures}
We introduce the complexity measure, which counts the number of queries made before the algorithm finds an approximate stationary point.
\begin{definition}
\label{def:query-complexity}
For $\eps>0$ and $A\in\Atwo$, write $(z_t)_{t\geq0}=A[f]$ and define
\begin{equation}
T_\eps(A,f):=
\inf\left\{t+1:
\|\nabla f(z_t)\|\leq\eps,\quad t=0,1,\ldots
\right\},
\label{eq:hitting-time}
\end{equation}
We set $T_\eps(A,f)=\infty$ if the set on the RHS of \eqref{eq:hitting-time} is empty.
For a function class $\cF$ and an algorithm class
$\cA\subseteq\Atwo$, define
\begin{align}
T_\eps(A,\cF)&:=\sup_{f\in\cF}T_\eps(A,f),
\label{eq:worst-case-complexity}\\
T_\eps(\cA,\cF)&:=\inf_{A\in\cA}T_\eps(A,\cF)
=\inf_{A\in\cA}\sup_{f\in\cF}T_\eps(A,f).
\label{eq:oracle-benchmark}
\end{align}
\end{definition}

Querying the first $\eps$-stationary point at index $m$ gives $T_\eps(A,f)=m+1$ because the initial query $x_0$ counts as one.
The infimum in \eqref{eq:oracle-benchmark} means the best algorithm in $\cA$ may use the information of both $\eps$ and $\cF$.

\subsection{Price of adaptivity}
\label{sec:poa}
The minimax error in \eqref{eq:oracle-benchmark} treats each
function class separately and does not by itself measure the cost of
using one algorithm for any possible paramters in the meta-class.
We use the price of adaptivity to measure this cost.
\begin{definition}[Price of adaptivity~\cite{carmon2026price}]
\label{def:poa}
Fix a target tolerance $\eps>0$ and a meta-class $\cM$.
Let $\cA\subseteq\Atwo$ be a comparison class with
$0<T_\eps(\cA,\cF)<\infty$ for every $\cF\in\cM$.
The price of adaptivity of $A\in\Atwo$, relative to $\cA$, is
\begin{equation}
\PoA_\eps(A,\cM;\cA):=
\sup_{\cF\in\cM}
\frac{T_\eps(A,\cF)}{T_\eps(\cA,\cF)}.
\label{eq:poa}
\end{equation}
\end{definition}

The numerator uses the same algorithm across the meta-class. In the
denominator, the comparison algorithm may be chosen separately for each
class and target tolerance~(see~\citet[Remark~1]{carmon2026price})

\citet[Section~1]{carmon2026price}
illustrate the motivation for the price of adaptivity in stochastic convex optimization. A similar illustration in our TR setting is a fixed-radius method tuned to the known upper bound $M_+$, which may choose an unnecessarily small radius when $M\ll M_+$, as a result, the method can converge, howewer it will pay an extra cost for being conservative.~(see \Cref{lem:known-upper}).

In our setting, we use the meta-class  $\cM(\mathcal{V},\mathcal{W},L)$ defined in \eqref{eq:bounded-meta-class} and the class $\mathcal{A}_2$ defined in \Cref{def:second-order-algorithms} as the comparison class.  Then the form of the PoA \eqref{eq:poa} becomes
\begin{equation}
\PoA_\eps(A,\cM(\mathcal{V},\mathcal{W},L);\Atwo)
=\sup_{D\in\mathcal{V}}\sup_{M\in\mathcal{W}}
\frac{T_\eps(A,\cF(D,M,L))}
{T_\eps(\Atwo,\cF(D,M,L))}.
\label{eq:joint-poa}
\end{equation}
In \eqref{eq:joint-poa}, the algorithm $A$ may use the public inputs
$(\eps,\mathcal{V},\mathcal{W},L)$. It is compared with the best algorithm
in $\Atwo$, which may additionally use the exact values of $D$ and $M$.
When studying the PoA of not knowning $D,M$ over an algorithm class $\cA$, we allow a separate
choice of algorithm at each target tolerance $\eps$. To study the cost of not
knowing $\eps$, we instead consider the asymptotic 
$\limsup_{\eps\downarrow0}\PoA_\eps(A,\cM;\Atwo)$,
which means $A$ is fixed when we decrease $\eps$ to $0$.

Next, we introduce basic some properties of PoA, which are direct results of the definition. First,
let $\mathcal{B}_1\subseteq\mathcal{B}_2\subseteq\Atwo$.
Then
\begin{equation}
 \PoA_\eps(A,\cM;\mathcal{B}_1)\leq\PoA_\eps(A,\cM;\mathcal{B}_2).
\label{eq:comparison-monotonicity}
\end{equation}
Thus, a larger comparison class makes a PoA upper bound stronger and a lower bound weaker.

Second, for lower bounds we use the hard-instance comparison from
\cite[Equation~(10)]{carmon2026price}:
if $f_i\in\cF_i\in\cM$, $1\leq i\leq n$, then
\begin{equation}
\PoA_\eps(A,\cM;\cA)
\geq
\max_{1\leq i\leq n}
\frac{T_\eps(A,f_i)}{T_\eps(\cA,\cF_i)}.
\label{eq:poa-hard-instances}
\end{equation}
This follows by restricting the supremum in \eqref{eq:poa} to the
selected classes and the numerator in each class to its chosen instance.

A natural goal is to design an algorithm whose PoA remains bounded independently of the uncertainty ratios. This goal is closely related to the notion of consistent adaptivity introduced by 
\citet[Definition~1]{hamad2022consistently}.
\begin{definition}
\label{def:consistent-adaptivity}
A method is consistently adaptive if it achieves the optimal
worst-case complexity up to a universal multiplicative constant and
additive polylogarithmic terms, without knowing the problem parameters.
\end{definition}
In our setting, consistent adaptivity implies that the asymptotic PoA is bounded by a universal constant, independently of the uncertainty ranges, since the additive polylogarithmic terms become negligible relative to the optimal worst-case complexity as $\eps$ tends to zero.

%% file: sections/algorithm_classes.tex
\section{Trust-region algorithms and radius policies}
\label{sec:algorithm}
In this section, we first introduce a common trust region framework with exact Hessians and subproblem solutions in \Cref{alg:tr}.
At each iterate, we solve \eqref{eq:tr-subproblem} exactly to get a step $s_k$.
The optimality conditions
\cite{conn2000trust} give that there exists a multiplier $\lambda_k\geq0$ such that
\begin{equation}
 (\nabla^2 f(x_k)+\lambda_kI)s_k=-\nabla f(x_k),
 \qquad
 \nabla^2 f(x_k)+\lambda_kI\succeq0,
 \qquad
 \lambda_k(\Delta_k-\norm{s_k})=0.
\label{eq:kkt}
\end{equation}

Let $\mathcal{H}_k$ denote the all information after querying
$y_{k+1}=x_k+s_k$:  iterates, trial points, radii,
and the oracle information.  A policy
$\Pi=(\Pi_k)_{k\geq0}$ chooses
$$
(a_k,\Delta_{k+1})=\Pi_k(\mathcal{H}_k),
\qquad a_k\in\{0,1\},\qquad 0<\Delta_{k+1}<\infty,
$$
and sets $x_{k+1}=x_k+a_ks_k$.
The policies are arbitrary deterministic maps. The initial radius $\Delta_0$ and the policy are selected before
the first query. We write $\TR(\Delta_0,\Pi)$ for the common framework in \cref{alg:tr}. Specifically, for $A=\TR(\Delta_0,\Pi)$, the query sequence is
$
A[f]=(x_0,y_1,y_2,\ldots).
$

\begin{algorithm}[tb!h]
\caption{Exact trust-region method $\TR(\Delta_0,\Pi)$}
\label{alg:tr}
\begin{algorithmic}[1]
\Require $x_0=0$, $0<\Delta_0<\infty$, and a deterministic policy $\Pi$.
\For{$k=0,1,2,\ldots$}
  \State Solve \eqref{eq:tr-subproblem} exactly and obtain
  $(s_k,\lambda_k)$ satisfying \eqref{eq:kkt}.
  \State Set $y_{k+1}=x_k+s_k$.
  \State Compute $\rho_k$ from \eqref{eq:ratio}.
  \State Choose $(a_k,\Delta_{k+1})=\Pi_k(\mathcal{H}_k)$, with
  $a_k\in\{0,1\}$ and $0<\Delta_{k+1}<\infty$.
  \State Set $x_{k+1}=x_k+a_ks_k$.
\EndFor
\end{algorithmic}
\end{algorithm}

We then define the step-bound trust
region and ratio-only trust region classes by imposing different restrictions
on the policy $\Pi$. Finally, we compare the two classes and relate them to
conventional TR in the textbook.

\subsection{Step-bound trust region policies}
\label{sec:sbtr-policies}
The first class is defined based on the philosophy of the trust region idea: when the actual reduction meets or exceeds the predicted reduction, the trial step is accepted and the next radius cannot be smaller than the current step length.
Specifically, we impose the following restriction:
\begin{equation}
\label{eq:perfect-agreement}
\rho_k\geq1
\quad\Longrightarrow\quad
a_k=1, \ \Delta_{k+1}\geq\|s_k\|.
\end{equation}
This does not require $\Delta_{k+1}\geq\Delta_k$.
We set no restriction when $\rho_k<1$.
\begin{definition}
\label{def:step-bound-tr}
The step-bound trust region class is
\begin{equation}
\ASBTR:=
\left\{\TR(\Delta_0,\Pi):
\Pi\text{ satisfies \eqref{eq:perfect-agreement}}\right\}
\subseteq\Atwo.
\label{eq:native-class}
\end{equation}
\end{definition}

\subsection{Ratio-only trust region radius policies}
\label{sec:ratio-policies}
The step-bound restriction \eqref{eq:perfect-agreement} constrains radius updates when the reduction ratio is at least one. We now take a complementary approach: we allow arbitrary positive radius changes but restrict the information used to choose them to past reduction ratios and public inputs. This allows us to investigate whether such ratio-only updates can achieve consistent adaptivity.

For a method $A=\TR(\Delta_0,\Pi)$, we require its radii to have the form
\begin{equation}
 \Delta_0=\Phi_0(\mathcal{V},\mathcal{W},L),\qquad
 \Delta_{k+1}=\Phi_{k+1}
 (\mathcal{V},\mathcal{W},L;\rho_0,\ldots,\rho_k),
 \label{eq:ratio-radius-policy}
\end{equation}
where the radius policies are arbitrary deterministic functions taking positive
finite values. Identical public inputs and ratio histories yield identical radii under
the same policies.
In addition, the acceptance decision is subject to
\begin{equation}
 \rho_k\geq1\quad\Longrightarrow\quad a_k=1.
 \label{eq:ratio-mandatory-acceptance}
\end{equation}
We conclude the ratio-only class in the following definition.

\begin{definition}
\label{def:ratio-only}
The ratio-only trust region class is
\begin{equation}
\ARO:=\left\{\TR(\Delta_0,\Pi):
(\Delta_0,\Pi)\text{ satisfy
\eqref{eq:ratio-radius-policy}--\eqref{eq:ratio-mandatory-acceptance}}\right\}
\subseteq\Atwo.
\label{eq:ratio-class}
\end{equation}
\end{definition}

\subsection{Conventional TR methods and the relation between the classes}
\label{sec:class-comparison}

\begin{remark}
\label{rem:standard-special-case}
Consider the
conventional TR method \citep[Chapter~6]{conn2000trust}
with exact Hessians and exact subproblem solver.  It fixes algorithmic constants
$0<\eta_0\leq\eta_1<\eta_2<1$, $0<\gamma_1<1<\gamma_2$, and
$0<\Delta_0\leq\Delta_{\max}<\infty$, and use the policy
\begin{equation}
\begin{gathered}
a_k=\mathbf{1}_{\{\rho_k\geq\eta_0\}},\qquad
\Delta_{k+1}=\begin{cases}
\gamma_1\Delta_k,&\rho_k<\eta_1,\\
\Delta_k,&\eta_1\leq\rho_k<\eta_2,\\
\min\{\gamma_2\Delta_k,\Delta_{\max}\},&\rho_k\geq\eta_2.
\end{cases}
\end{gathered}
\label{eq:classical-radius-rule}
\end{equation}
Thus this method belongs to $\ASBTR\cap\ARO$.
The conventional TR method in the textbook by
\citet[Algorithm~4.1]{nocedal2006numerical}, which expands the radius only when
$\|s_k\|=\Delta_k$, also belongs to $\ASBTR$ in the exact setting.
\end{remark}

We also remark that the classes $\ASBTR$ and $\ARO$ are incomparable.  A ratio-only policy
may halve the radius after every trial; on a ratio-$1$ boundary trial,
this violates \eqref{eq:perfect-agreement}.  Conversely, the update
$\Delta_{k+1}=\Delta_k(1+\norm{\nabla f(x_k)})$ satisfies the step-bound condition but uses
information other than the ratio history.

%% file: sections/gtr_adaptivity.tex
\section{The price of adaptivity for
\texorpdfstring{$\ASBTR$}{step-bound trust region}}
\label{sec:game}

\Cref{sec:unknown-smoothness} determines the sharp price over the uncertainty ranges of $D, M$ when
an algorithm is allowed to use $\eps$. \Cref{sec:target-free} studies
the asymptotic price for a fixed algorithm as $\eps\downarrow0$.

\subsection{Known-target PoA}
\label{sec:unknown-smoothness}
In this subsection, the algorithm may use $(\eps,\mathcal{V},\mathcal{W},L)$
and the full oracle history, as allowed by \cref{def:step-bound-tr}. We first present the main theorem.
\begin{theorem}
\label{thm:native-separation}
For every fixed positive finite uncertainty ranges
$\mathcal{V},\mathcal{W}$, $L\in\{1,\infty\}$, and
\begin{equation}
0<\eps\leq\min\left\{
\frac{D_+^{2/3}M_-^{1/3}}{(128\sqrt{c_1})^{2/3}},
\frac{L^2}{128^2c_1\kappa_M M_+}
\right\},
\label{eq:native-separation-regime}
\end{equation}
where $c_1\geq1$ is a numerical constant defined in
\eqref{eq:cutoff-constant}, we have
\begin{equation}
\inf_{A\in\ASBTR}
\PoA_\eps\bigl(A,\cM(\mathcal{V},\mathcal{W},L);\Atwo\bigr)
=\Theta(\sqrt{\kappa_M}).
\label{eq:native-separation-rate}
\end{equation}
\end{theorem}
\Cref{thm:native-separation} shows a tight PoA result for sufficiently small
$\eps$ as in \eqref{eq:native-separation-regime}, which suffices to rule out
consistent adaptivity for $\ASBTR$. We prove the upper bound in \Cref{sec:known} by modifying the fixed-radius trust
region method, attaining the $O(\sqrt{\kappa_M})$ PoA, and the matching lower bound
in \Cref{sec:native-separation} by constructing a chain-like hard instance.

\subsubsection{Upper bound for PoA}
\label{sec:known}

We compare the query cost of a fixed-radius method tuned to $M_+$ with
the optimal complexity for known $D$ and $M$.

\begin{lemma}
\label{lem:known-upper}
Let $D,\eps>0$ and $M_+>0$.
There exists $A^{\mathrm{fix}}\in\ASBTR\cap \ARO$ such that
\begin{equation}
T_\eps\bigl(A^{\mathrm{fix}},\cF(D,M,\infty)\bigr)
\leq 1+\ceil{6D\sqrt{M_+}\eps^{-3/2}}, \qquad \forall M\leq M_+.
\label{eq:known-upper-bound}
\end{equation}
\end{lemma}

\begin{proof}
Set $\Delta_0:=\frac{1}{2}\sqrt{\eps/M_+}$ and let $A^{\mathrm{fix}}$ keep
$\Delta_k=\Delta_0$ at every iteration and accept the trials with
$\rho_k\geq1/2$, by definition 
$A^{\mathrm{fix}}\in\ASBTR\cap\ARO$.

Fix $f\in\cF(D,M,\infty)$.  For any $k$ with
$\Delta_k\leq\frac{1}{2}\sqrt{\eps/M}$ and
$\norm{\nabla f(x_k+s_k)}>\eps$, \eqref{eq:kkt} and Taylor's theorem give
$$
\begin{gathered}
 \|\nabla f(x_k+s_k)+\lambda_k s_k\|=\|\nabla f(x_k+s_k)-\nabla f(x_k) -\nabla^2 f(x_k)s_k\| \le \frac{M}{2}\|s_k\|^2,\\
 \pred_k=\frac{1}{2}s_k^\top(\nabla^2 f(x_k)+\lambda_kI)s_k
       +\frac{1}{2}\lambda_k\norm{s_k}^2
 \geq\frac{1}{2}\lambda_k\norm{s_k}^2.
\end{gathered}
$$
Consequently,
$$
 \lambda_k\norm{s_k}\ge \|\nabla f(x_k+s_k)\|-\frac{M}{2}\|s_k\|^2>
 \eps-\frac{M}{2}\Delta_k^2\geq\frac{7\eps}{8}>0.
$$
Thus $\lambda_k>0$, and complementarity gives $\norm{s_k}=\Delta_k$.
Now $\pred_k>7\eps\Delta_k/16$ and, by the second-order Taylor remainder bound, 
$|\ared_k-\pred_k|\leq M\Delta_k^3/6\leq\eps\Delta_k/24$, so
\begin{equation}
 \norm{s_k}=\Delta_k,\qquad
 \rho_k>5/6,\qquad \ared_k>\eps\Delta_k/3.
\label{eq:small-radius-trial}
\end{equation}

Since the fixed radius $\frac{1}{2}\sqrt{\eps/M_+}$ ($\leq\frac{1}{2}\sqrt{\eps/M}$) satisfies the condition $\Delta_k\leq\frac{1}{2}\sqrt{\eps/M}$, \eqref{eq:small-radius-trial} holds.
Therefore $x_{k+1}=x_k+s_k$ and
$f(x_k)-f(x_{k+1})=\ared_k>\eps\Delta_0/3$.
If the first $\ceil{3D/(\eps \Delta_0)}$ trials all satisfy $\norm{\nabla f(x_k+s_k)}>\eps$, then the total function value decrease $\ceil{3D/(\eps \Delta_0)}\eps \Delta_0/3\geq D\geq f(x_0)-\inf f$, a contradiction.
Including the initial query gives \eqref{eq:known-upper-bound}.
\end{proof}
Next, we determine the optimal worst-case complexity of the comparison
class using the results of \citet{carmon2020lower}, which we use in the denominator of the PoA. The only difference is that we additionally verify the uniform boundedness of the Hessian when $\eps$ is small enough.
\begin{corollary}
\label{prop:benchmark}
For every $D,M,\eps>0$ and $L\in\{1,\infty\}$ satisfying 
$\eps\leq  \frac{L}{23^2 M}$, we have
\begin{equation}
T_\eps(\cA,\cF(D,M,L))
=\Theta(1+D\sqrt{M}\eps^{-3/2}),\qquad
\cA\in\bigl\{\Atwo,\ASBTR,\ARO\bigr\}.
\label{eq:bounded-benchmark}
\end{equation}
\end{corollary}
\begin{proof}
For each integer $n\geq1$, let $\bar{f}_n$ be the zero-chain from
\citet[Section~4]{carmon2020lower}.
Their Lemma~3 and the analysis in Appendix~B.2 give
\begin{equation}
\bar{f}_n(0)-\inf\bar{f}_n\leq12n,\qquad
\norm{\nabla^2\bar{f}_n}_{\sup}\leq2^{21},\qquad
L_2(\bar{f}_n)\leq2^{33}.
\label{eq:carmon-two-smoothness-bounds}
\end{equation}
For any $\tau>0,\ n\in\N$ and $U\in\R^{(2n+1)\times n}$ with orthonormal columns, let
$f_U(x):=\eps\tau\,\bar{f}_n(U^\top x/\tau)$. By their Proposition~2 and the proof of Theorem~1,
for every $A\in\Atwo$ there exists such a $U_A \in \R^{(2n+1)\times n}$ such that $T_\eps(A,f_{U_A})\geq n+1$.
It remains to verify $f_{U_A}\in \cF(D,M,L)$ with careful choice of $\tau,n$. By the scaling of $f_{U_A}$
\begin{equation}
D_{f_{U_A}}\leq12n\eps\tau, \qquad L_2(f_{U_A})\leq\frac{2^{33}\eps}{\tau^2}, \qquad
\norm{\nabla^2f_{U_A}}_{\sup}
\leq\frac{2^{21}\eps}{\tau}.
\label{eq:carmon-capped-scaling}
\end{equation}
Let $\tau:=\sqrt{2^{33}\eps/M}, \ n:=\floor{D/(12\eps\tau)}$. If $n\geq 1$, using \eqref{eq:carmon-capped-scaling} and the assumed bound on $\eps$ give $f_{U_A}\in\cF(D,M,L)$.
Therefore, we have
$
T_\eps(\Atwo,\cF(D,M,L))
\geq n+1
=\Omega(1+D\sqrt{M}\eps^{-3/2}).
$ If $n=0$, then \eqref{eq:bounded-benchmark} holds trivially.

For the upper bound of $T_\eps(A,\cF(D,M,L))$, apply \cref{lem:known-upper} with $M_+=M$,
$$
T_\eps(\Atwo,\cF(D,M,L))
\leq T_\eps(\cA,\cF(D,M,L))
\leq T_\eps(A^{\mathrm{fix}},\cF(D,M,L)),\qquad
\cA\in\{\ASBTR,\ARO\},
$$
which concludes the proof.
\end{proof}
The minimax complexity above shows that $\ASBTR$ and $\ARO$ are as powerful as $\Atwo$ in the sense of worst-case complexity when the problem parameters are known. Therefore \Cref{thm:native-separation} shows that there is a fundamental difference between knowing and not knowing the parameters. Next, we prove the upper bound of PoA in \Cref{thm:native-separation}.
\begin{proof}[Upper bound in \cref{thm:native-separation}]
Use $A^{\mathrm{fix}}\in\ASBTR$.
For every $D\in\mathcal{V}$ and $M\in\mathcal{W}$,
\cref{lem:known-upper} gives
$$
T_\eps(A^{\mathrm{fix}},\cF(D,M,L))
\leq1+\ceil{6D\sqrt{M_+}\eps^{-3/2}}
.
$$
\eqref{eq:native-separation-regime} ensures the minimax bound
\eqref{eq:bounded-benchmark} for every $M\in\mathcal{W}$. Therefore we could apply \cref{prop:benchmark}, then
$$
\frac{T_\eps(A^{\mathrm{fix}},\cF(D,M,L))}
{T_\eps(\Atwo,\cF(D,M,L))}
=O\!\left(\frac{1+D\sqrt{M_+}\eps^{-3/2}}
{1+D\sqrt{M}\eps^{-3/2}}\right)
=O(\sqrt{M_+/M}).
$$
Taking the supremum proves $
\PoA_\eps(A^{\mathrm{fix}},\cM(\mathcal{V},\mathcal{W},L);\Atwo)
=O(\sqrt{\kappa_M}).$
\end{proof}

\subsubsection{Lower bound for PoA}
\label{sec:native-separation}
For an arbitrary $A\in\ASBTR$, by \eqref{eq:poa} and $D_+\in\mathcal{V}$,
$$
\PoA_\eps(A,\cM(\mathcal{V},\mathcal{W},L);\Atwo)
\geq\sup_{M\in\mathcal{W}}
\frac{T_\eps(A,\cF(D_+,M,L))}
{T_\eps(\Atwo,\cF(D_+,M,L))}.
$$
Thus it suffices to construct both hard instances with initial gap at most $D_+$ to see if we could achieve tight lower bound of $\Omega(\sqrt{\kappa_M})$.
Throughout the lower bound proof, write $D:=D_+$ and denote
$X_M:=D\sqrt{M}\eps^{-3/2},
X_\pm:=D\sqrt{M_\pm}\eps^{-3/2}.$

\paragraph{Proof outline.}
Run $A$ on a quadratic function $f_-\in \cF(D,M_-,L)$ with stationary points far away from $0$.
If %
all of the first $\Theta(X_+)$ steps have length less than $\sigma=\Theta(\sqrt{\eps/M_+})$, then $f_-$ suffices to show the $\Omega(\sqrt{\kappa_M})$ PoA lower bound.
Otherwise, we splice a Newton chain into $f_-$ at the endpoint of the first step
of length at least $\sigma$. The attachment point is chosen based on the behavior of $A$ on $f_-$, but the resulting hard instance is a single fixed function. The step-bound condition then
forces the algorithm to follow the Newton chain. The property of the Newton chain guarantees the iterates all have gradient
norm greater than $\eps$.

\paragraph{A Newton chain.}
Inspired by \citet{cartis2013an}, we construct a function called Newton chain such that, starting from $x_0=0$, the first $N$ Newton steps all have length $\sigma$, and the gradient norm of the iterates remain greater than $\eps$. For algorithms in $\ASBTR$, once the radius is at least
$\sigma$, \eqref{eq:perfect-agreement} makes the algorithm to follow the chain strictly. In contrast to the construction in \citet{cartis2013an}, our construction allows us to bound the initial suboptimality gap and Hessian Lipschitz constant explicitly.

We use the fixed auxiliary smooth cutoffs $\beta\in C^\infty(\R;[0,1])$, with
$\beta(x)=0, \ x\in(-\infty,0]$ and $\beta(x)=1, \ x\in[1,\infty)$, and
$\zeta\in C_c^\infty(\R;[0,1])$, supported in $[-1,1]$ and $\zeta(x)=1$
near $x=0$. Their explicit formulas are given in
\eqref{eq:explicit-smooth-cutoffs} in
\Cref{sec:construction-smoothness}.
For $\eps,\sigma>0$, define auxiliary functions
\begin{equation}
\Psi_\sigma(x):=x\zeta(x/\sigma),\quad
V(t):=-1+\frac{\sin(2\pi t)}{2\pi},\quad
W(t):=-t-\frac{\sin(2\pi t)}{2\pi}
       +\frac{1-\cos(2\pi t)}{2\pi^2}.
\label{eq:quantitative-profiles}
\end{equation}
For an integer $N\geq1$, let
\begin{equation}
W_N(t):=-N+\bigl(1-\beta(t-N)\bigr)W(t-N).
\label{eq:terminated-profile}
\end{equation}
Since $W(t)+t$ is 1-periodic, we have $W_N(t)=W(t)$ for $t\in(-\infty,N]$ and $W_N(t)=-N$ for
$t\in[N+1,\infty)$.
Let $B>0$, the Newton chain is
\begin{gather}
  \label{eq:direct-treadmill-coefficients}
f_N(x,y):=\frac{B}{2}x^2+2\eps\Psi_\sigma(x)V(y/\sigma)
          +\frac{4\eps^2}{B}W_N(y/\sigma).\\
\label{eq:basic-property-chain}
      \nabla f_N(0,j\sigma)
      =-\begin{pmatrix}2\eps\\ \frac{8\eps^2}{B\sigma}\end{pmatrix}, \qquad
      \nabla^2 f_N(0,j\sigma)
      =\begin{pmatrix}
          B & \frac{2\eps}{\sigma}\\
          \frac{2\eps}{\sigma} & \frac{8\eps^2}{B\sigma^2}
        \end{pmatrix}\succ0, \qquad
      0\leq j\leq N,\\
      f_N(0,j\sigma) - f_N(0,(j+1)\sigma)
      =4\eps^2/B, \qquad 0\leq j\leq N-1.
\end{gather}
In the following \Cref{lem:quantitative-treadmill} we show that for any algorithm $A\in\ASBTR$ with initial radius larger than $\sigma$, the first $N$ iterates are fixed due to the property on the Newton chain.

\begin{lemma}
\label{lem:quantitative-treadmill}
Let $\eps,\sigma,B>0$ and $N\geq1$ be an integer. Let $f_N$ be defined as in \eqref{eq:direct-treadmill-coefficients}.
Any $A\in\ASBTR$ with $A[f_N]_0=(0,0)$ and $\Delta_0\geq\sigma$
satisfies $A[f_N]_j=(0,j\sigma)$ for $0\leq j\leq N$.
\end{lemma}

\begin{proof}
From \eqref{eq:basic-property-chain}, $(0,\sigma)^\top$ is the unique minimizer of the subproblem at $(0,0)$. Its predicted and actual decreases
both equal $4\eps^2/B$, so by \eqref{eq:perfect-agreement}, $A$ accepts it and
gives $\Delta_{1}\geq\sigma$. Induction concludes the proof.
\end{proof}
The lemma suggests the following idea: when an algorithm $A\in\ASBTR$ is applied to a function $f$ and its radius is at least $\sigma$, we can splice a Newton chain into $f$ so that $A$ continues as if it is performed on the chain from the origin.
\paragraph{A quadratic and a smooth splice.}

We now specify the quadratic function and how we splice the Newton chain into it as we mentioned in the proof outline.

For $D>0$, define
\begin{equation}
Q(y):=\frac{8\eps^2}{D}\left(y-\frac{D}{8\eps}\right)^2,\qquad
f_-(x,y):=\frac{B}{2}x^2+Q(y).
\label{eq:low-quadratic-witness}
\end{equation}
This function has gap $D/8$ and constant Hessian
$\operatorname{diag}(B,16\eps^2/D)$.
At $(0,v)$ with $v<D/(8\eps)$, its unique trust-region step is
$
\min\{\Delta,D/(8\eps)-v\}e_2.
$
Every such nonzero step has ratio $1$ and is accepted by any $A\in\ASBTR$.

\begin{figure}[tb]
\centering
\begin{minipage}[t]{0.49\textwidth}
\centering
\includegraphics[width=\linewidth]{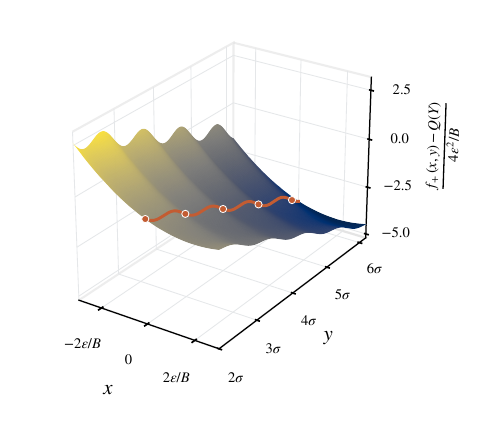}
\par\small (a) Newton chain
\end{minipage}\hfill
\begin{minipage}[t]{0.49\textwidth}
\centering
\includegraphics[width=\linewidth]{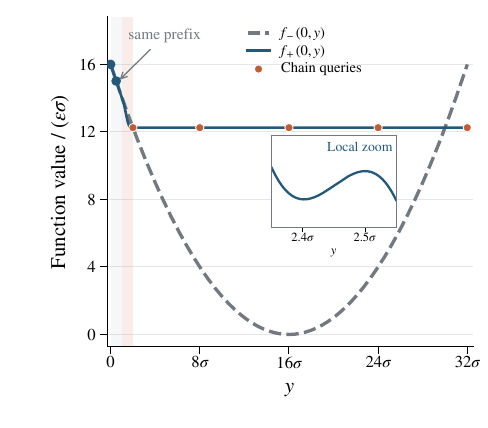}
\par\small (b) $y$-axis traces
\end{minipage}
\caption{Visualization of \eqref{eq:transcript-splice}.
We take $\sigma=10^{-3}$, $Y=2\sigma$, $M_-=1/4$, $M_+=1$,
$\eps=\sigma^2/(4c_1)$, and $D=128\eps\sigma$;
$N,B$ follow \eqref{eq:curvature-choice}.
The left panel shows the first $4$ steps of the Newton chain.
The right panel plots $f_\pm(0,y)/(\eps\sigma)$.
They coincide on $[0,\sigma]$, and the splice occupies $[\sigma,2\sigma]$.
The inset plots $f_+(0,y)/(\eps\sigma)$ over
$[2.35\sigma,2.55\sigma]$ to show the small local rise.
Orange markers show selected Newton-chain queries.}
\label{fig:sbtr-hard-instance}
\end{figure}

Suppose we splice the Newton chain at the endpoint of the first step of length at least $\sigma$.
Then the splice point $Y$ satisfies $\sigma\leq Y\leq D/(8\eps)$.
Set
\begin{equation}
\alpha(y):=\beta\!\left(\frac{y-Y+\sigma}{\sigma}\right),\qquad
f_{+,N,Y}(x,y):=(1-\alpha(y))f_-(x,y)
+\alpha(y)\left[Q(Y)+f_N(x,y-Y)\right].
\label{eq:transcript-splice}
\end{equation}
For $y\leq Y-\sigma$, this equals $f_-$, while for $y\geq Y$,
it equals $Q(Y)+f_N(x,y-Y)$.
The splice interval is $[Y-\sigma,Y]$.
\Cref{fig:sbtr-hard-instance} illustrates the hard instance.
\begin{proposition}
\label{prop:splice-regularity}
Let $\eps,D,\sigma,B>0$, let $N\geq1$ be an integer, and suppose
$\sigma\leq Y\leq D/(8\eps)$.
With $c_1$ defined in \eqref{eq:cutoff-constant},
the function $f_+:=f_{+,N,Y}$ in \eqref{eq:transcript-splice}
belongs to $\Clb(\R^2)$ and satisfies
\begin{equation}
D_{f_+}\leq\frac{D}{8}+\frac{4(N+2)\eps^2}{B},\quad L_2(f_+)\leq c_1
\left(\frac{2\eps}{\sigma^2}+\frac{4\eps^2}{B\sigma^3}\right), \quad \|\nabla^2f_+\|_{\sup}
\leq B+c_1\left(\frac{2\eps}{\sigma}+\frac{4\eps^2}{B\sigma^2}\right).
\label{eq:quantitative-smoothness}
\end{equation}
\end{proposition}
\begin{proof}
Apply \cref{lem:construction-gap,lem:construction-smoothness} in
\Cref{sec:construction-smoothness}.
\end{proof}
Next, we show that for any $A\in\ASBTR$ that takes a step of length at least $\sigma$ when applied to $f_-$, 
we can construct an adversarial spliced function on which the method performs poorly. The splice preserves all oracle information obtained before that step and keeps its reduction ratio equal to one.
\begin{lemma}
\label{lem:quantitative-entrance}
Let $\eps,D,\sigma,B>0$ and $N\geq1$ be an integer.
Fix $A\in\ASBTR$ and write $A[f_-]_j=(0,v_j)$.
Suppose there exists an index $j\geq0$ with $v_{j+1}-v_j\geq\sigma$,
and let $p$ be the first such index.
Set $Y:=v_{p+1}\in[\sigma,D/(8\eps)]$ and $f_+:=f_{+,N,Y}$.
Then
\begin{equation}
A[f_+]_j=A[f_-]_j, \ (0\leq j\leq p+1), \qquad
A[f_+]_{p+1+j}=(0,Y+j\sigma), \ (0\leq j\leq N).
\label{eq:splice-query-prefix}
\end{equation}
\end{lemma}

\begin{proof}
Since $v_j\leq Y-\sigma$ for $j\leq p$, we have
$f_+(x,y)=f_-(x,y)$ for $y\leq Y-\sigma$, therefore,
$A[f_+]_j=A[f_-]_j$ for $0\leq j\leq p$.
$A[f_-]$ and $A[f_+]$ therefore propose the same next trial $(0,Y)$, where
$$
\rho_p
=\frac{\ared_p}{\pred_p}
=\frac{f_+(0,v_p)-f_+(0,Y)}{m_p(0)-m_p(s_p)}
=\frac{Q(v_p)-Q(Y)}{Q(v_p)-Q(Y)}
=1.
$$
Thus the trial is accepted and $\Delta_{p+1}\geq Y-v_p\geq\sigma$
by \eqref{eq:perfect-agreement}.
Applying the argument of \cref{lem:quantitative-treadmill} to
$Q(Y)+f_N(x,y-Y)$ gives \eqref{eq:splice-query-prefix}.
\end{proof}

We now complete the proof by choosing the parameters in our construction.
\begin{equation}
\sigma:=2\sqrt{\frac{c_1\eps}{M_+}},\qquad
N:=\ceil{\sqrt{\kappa_M}(1+X_+)},\qquad
B:=\frac{32(N+2)\eps^2}{D}.
\label{eq:curvature-choice}
\end{equation}
The parameters are chosen so that $\sigma$ controls the Hessian Lipschitz constant, $N$ provides a sufficiently long Newton chain for the desired PoA lower bound, and $B$ ensures the required initial suboptimality gap bound.
We first verify 
$f_-\in \cF(D,M_-,L)$ and $f_+\in\cF(D,M_+,L)$. 
For $f_-$, \eqref{eq:low-quadratic-witness}    gives $D_{f_-}=D/8$. For the case $L=1$, using \eqref{eq:curvature-choice}, we have
\begin{equation}\label{eq:range-B}
\|\nabla^2f_-\|_{\sup}
=\max\left\{B,\frac{16\eps^2}{D}\right\}=B
=\frac{32(N+2)\eps^2}{D}\leq 64\sqrt{\kappa_M M_+\eps}
\leq \frac{1}{2\sqrt{c_1}}\leq1.
\end{equation}
The first inequality follows from \eqref{eq:curvature-choice} and \eqref{eq:native-separation-regime};
the second follows from \eqref{eq:native-separation-regime} with $L=1$;
and the third follows from $c_1\geq1$.
Thus $f_-\in\cF(D,M_-,L)$.

For $f_+:=f_{+,N,Y}$ with $\sigma\leq Y\leq D/(8\eps)$, using the bounds in
\cref{prop:splice-regularity}
$$
D_{f_+}\leq\frac{D}{8}+\frac{4(N+2)\eps^2}{B}
=\frac{D}{8}+\frac{D}{8}=\frac{D}{4}\leq D,
$$
where the first equality uses \eqref{eq:curvature-choice}.
For the Hessian Lipschitz constant, \cref{prop:splice-regularity} gives
$$
L_2(f_+)
\leq c_1\left(\frac{2\eps}{\sigma^2}
+\frac{4\eps^2}{B\sigma^3}\right)
\leq\frac{4c_1\eps}{\sigma^2}=M_+.
$$
The second inequality uses $B\sigma\geq2\eps$, since
$
\frac{B\sigma}{2\eps}
=\frac{32\sqrt{c_1}(N+2)}{X_+}\geq1
$
by \eqref{eq:curvature-choice}.
For $L=1$, \cref{prop:splice-regularity} also gives
$$
\|\nabla^2f_+\|_{\sup}
\leq B+c_1\left(\frac{2\eps}{\sigma}
+\frac{4\eps^2}{B\sigma^2}\right)
\leq B+\frac{4c_1\eps}{\sigma}
\leq\frac{1}{2}+2\sqrt{c_1M_+\eps}
\leq\frac{1}{2}+\frac{1}{64\sqrt{\kappa_M}}<1.
$$
Here the second inequality uses $B\sigma\geq2\eps$;
the third uses $B\leq1/(2\sqrt{c_1})\leq1/2$ as in \eqref{eq:range-B} and \eqref{eq:curvature-choice};
the fourth uses \eqref{eq:native-separation-regime} with $L=1$.
Thus every such splice is in $\cF(D,M_+,L)$.

\begin{proof}[Completion of \cref{thm:native-separation}]
Run $A$ on the fixed quadratic $f_-$.
Denote the queried points as $z_j:=A[f_-]_j=(0,v_j)$,
and $r_j:=v_{j+1}-v_j$ for its step lengths.
If any $r_j\geq\sigma$, let $p$ be the first such index. 

\emph{Case 1: no such $p$ exists, or $p\geq \floor{\frac{D}{64\eps\sigma}}$.}
For $0\leq j\leq\floor{D/(64\eps\sigma)}$, all preceding steps are shorter than $\sigma$, so
\begin{equation}
0\leq v_j=\sum_{i=0}^{j-1}r_i\leq j\sigma\leq\frac{D}{64\eps},\qquad
\|\nabla f_-(z_j)\|=2\eps-\frac{16\eps^2}{D}v_j\geq\frac{7}{4}\eps.
\label{eq:low-quadratic-gradients}
\end{equation}
Thus 
\begin{equation}
T_\eps(A,f_-)\geq\floor{\frac{D}{64\eps\sigma}}+2
>\frac{X_+}{128\sqrt{c_1}}.
\label{eq:slow-crossing-lower}
\end{equation}
The optimal query complexity satisfies
$T_\eps(\Atwo,\cF(D,M,L))\leq6(1+X_M)$ by \cref{lem:known-upper}.
Applying \eqref{eq:poa-hard-instances} to
$f_-\in\cF(D,M_-,L)$  gives
\begin{equation}
\PoA_\eps(A,\cM(\mathcal{V},\mathcal{W},L);\Atwo)
\geq\frac{T_\eps(A,f_-)}{T_\eps(\Atwo,\cF(D,M_-,L))}
\geq\frac{X_+}{768\sqrt{c_1}(1+X_-)}
\geq\frac{\sqrt{\kappa_M}}{1536\sqrt{c_1}}.
\label{eq:endpoint-ratio-lower}
\end{equation}

\emph{Case 2: such an index $p$ exists and $p<\floor{\frac{D}{64\eps\sigma}}$.}
Set $Y:=v_{p+1}$ and choose $f_+:=f_{+,N,Y}$.
The preceding analyses give $f_+\in\cF(D,M_+,L)$ and \eqref{eq:splice-query-prefix}. For common queris in $[0,v_p]$, we have
$$
\|\nabla f_+(0,y)\|=\|\nabla f_-(0,y)\|\geq\frac{7}{4}\eps,
\qquad 0\leq y\leq v_p\leq Y-\sigma.
$$
At each subsequent query $(0,Y+j\sigma)$, $0\leq j\leq N$, the first
gradient component of $f_+$ is $-2\eps$.
Thus $T_\eps(A,f_+)\geq N+2$.
Applying \eqref{eq:poa-hard-instances} to
$f_+\in\cF(D,M_+,L)$ with the same minimax bound gives
$$
\PoA_\eps(A,\cM(\mathcal{V},\mathcal{W},L);\Atwo)
\geq\frac{T_\eps(A,f_+)}{T_\eps(\Atwo,\cF(D,M_+,L))}\geq\frac{N+2}{6(1+X_+)}
\geq\frac{\sqrt{\kappa_M}}{6}.
$$
Taking the infimum over $A\in \ASBTR$ proves the lower bound. Together with the upper bound of the PoA, we establish
\Cref{thm:native-separation}.
\end{proof}

\subsection{Asymptotic PoA for a fixed algorithm}
\label{sec:target-free}

Whereas \cref{thm:native-separation} allows an algorithm to use the tolerance
$\eps$, this subsection consider using a fixed $A$ for any
$\eps$. We show that even when both uncertainty ranges are singletons,
every fixed $A\in\ASBTR$ has unbounded leading-order PoA for either value of $L$.

\begin{corollary}
\label{cor:target-free-price}
Fix $D,M>0$, $A=\TR(\Delta_0,\Pi)\in\ASBTR$, and $L\in\{1,\infty\}$.
Then
\begin{equation}
\liminf_{\eps\downarrow0}\sqrt{\eps}\,
\PoA_\eps\bigl(A,\cM([D,D],[M,M],L);\Atwo\bigr)>0.
\label{eq:fixed-algorithm-poa}
\end{equation}
\end{corollary}
\begin{proof}
In \eqref{eq:transcript-splice}, take
$
B:=\tfrac{1}{2},
\sigma:=2\sqrt{c_1\eps/M},
N:=\floor{D/(64\eps^2)}-2, Y:=\Delta_0.
$
For all sufficiently small $\eps$, $\sigma\leq\Delta_0<D/(8\eps)$,
so \cref{prop:splice-regularity,lem:quantitative-entrance} give
$f_+:=f_{+,N,Y}\in\cF(D,M,L)$ and,
$$
A[f_+]_0=(0,0),\qquad
A[f_+]_{j+1}=(0,\Delta_0+j\sigma),\quad 0\leq j\leq N.
$$
The gradient norm at each of these queries is at least $2\eps$.
Thus \cref{lem:known-upper} yields
$$
\PoA_\eps\bigl(A,\cM([D,D],[M,M],L);\Atwo\bigr)
\geq\frac{N+2}{2+6D\sqrt{M}\eps^{-3/2}}
=\Omega\!\left((M\eps)^{-1/2}\right),
$$
which proves the claim.
\end{proof}

%% file: sections/ratio_adaptivity.tex
\section{The price of adaptivity for
\texorpdfstring{$\ARO$}{ratio-only trust region}}
\label{sec:ratio-adaptivity}
The results in \Cref{sec:game} raise the question of which features of
trust-region methods lead to the PoA. We show that a nontrivial
PoA is also unavoidable when we update the radius only based on past reduction ratios.
\Cref{sec:ratio-known-target} determines the sharp price when an algorithm
can use the tolerance $\eps$; \Cref{sec:ratio-cycling} gives the sharp
asymptotic price for one fixed algorithm for any tolerance $\eps$.

\subsection{Known-target PoA}
\label{sec:ratio-known-target}
Similar to \Cref{thm:native-separation}, we establish the PoA for $\ARO$.
\begin{theorem}
\label{thm:ratio-known-target}
For every fixed positive finite uncertainty ranges
$\mathcal{V},\mathcal{W}$, $L\in\{1,\infty\}$, and
\begin{equation}
0<\eps\leq\min\left\{
\frac{D_+^{2/3}M_-^{1/3}}{4c_2},
\frac{L^2}{4c_2\kappa_M M_+}
\right\},
\label{eq:ratio-known-regime}
\end{equation}
where $c_2$ is the numerical constant defined in
\eqref{eq:ratio-cutoff-constant}, we have
\begin{equation}
 \inf_{A\in\ARO}
 \PoA_\eps(A,\cM(\mathcal{V},\mathcal{W},L);\Atwo)
 =\Theta\bigl(1+\min\{\log\kappa_M,\log\kappa_D\}\bigr).
 \label{eq:ratio-known-price}
\end{equation}
\end{theorem}

As in \cref{thm:native-separation}, the second restriction in
\eqref{eq:ratio-known-regime} is valid only when $L=1$.
The upper bound follows from \Cref{lem:ratio-known-upper} and
\Cref{prop:benchmark}. The lower bound is analyzed in
\Cref{sec:ratio-log-lower}.

\subsubsection{Upper bound for PoA}
\label{sec:ratio-known-upper}
We establish the logarithmic PoA upper bound by designing a cyclic radius schedule based on the uncertainty ranges and $\eps$, using the smaller of two geometric grids of candidate values for $M$ and $D$. The schedule periodically revisits each grid point, ensuring that suitable radii are used sufficiently often. 
\begin{lemma}
\label{lem:ratio-known-upper}
Fix $\eps>0$ and positive finite uncertainty ranges $\mathcal{V},\mathcal{W}$.
There exists $A^{\mathrm{grid}}\in\ARO$ such that for every
$D\in\mathcal{V}$ and $M\in\mathcal{W}$,
\begin{equation}
 T_\eps\bigl(A^{\mathrm{grid}},\cF(D,M,\infty)\bigr)
 \leq\bigl(1+\ceil{\min\{\log_4\kappa_M,\log_2\kappa_D\}}\bigr)
       (6+36D\sqrt{M}\eps^{-3/2}).
 \label{eq:ratio-known-complexity}
\end{equation}
\end{lemma}

\begin{proof}
Define the smoothness grid $(m_i)$ and the gap grid $(B_i)$ by
$$
\begin{aligned}
 H_M&:=1+\ceil{\log_4\kappa_M}, & m_i&:=4^iM_-, & 0\leq i<H_M,\\
 H_D&:=1+\ceil{\log_2\kappa_D}, & B_i&:=2^iD_-, & 0\leq i<H_D.
\end{aligned}
$$
The method $A^{\mathrm{grid}}\in\ARO$ uses \cref{alg:tr} with pre-given radius schedule
\begin{equation}
 \Delta_k=
 \begin{cases}
 \tfrac{1}{2}\sqrt{\eps/m_{i_k}} & H_M\leq H_D,\\
 3B_{i_k}/(\eps n_k) & H_D<H_M,
 \end{cases}
 \qquad a_k=\mathbf{1}_{\{\rho_k\geq1/4\}},\qquad x_{k+1}=x_k+a_ks_k.
 \label{eq:ratio-grid-update}
\end{equation}
Here $H:=\min\{H_M,H_D\}$ is the number of grid points in the selected grid,
$i_k:=k\bmod H$, and $n_k:=1+\floor{k/H}$ counts visits to grid point $i_k$.

Fix $D\in\mathcal{V}$, $M\in\mathcal{W}$, and $f\in\cF(D,M,\infty)$.
We first note that, before an $\eps$-stationary point is queried, the acceptance rule gives
$f(x_{k+1})\leq f(x_k)$.

If $H_M\leq H_D$, consider
$i=\ceil{\log_4(M/M_-)}$ with $M\leq m_i<4M$.
Its radius is at most $\tfrac{1}{2}\sqrt{\eps/M}$ since $M \leq m_i$.
If all first $1+H_M\ceil{12D\sqrt{M}\eps^{-3/2}}$ queries are
not $\eps$-stationary point, then by \eqref{eq:small-radius-trial}, all $\ceil{12D\sqrt{M}\eps^{-3/2}}$ visits to grid point $i$ are accepted, and each decreases the objective by more than
$
 \frac{\eps\Delta_k}{3}
 =\frac{\eps^{3/2}}{6\sqrt{m_i}}
 >\frac{\eps^{3/2}}{12\sqrt{M}}
$ since $m_i < 4M$.
Then the total decrease exceeds $D$, a contradiction. Then
$T_\eps\bigl(A^{\mathrm{grid}},\cF(D,M,\infty)\bigr)\leq 1+H_M\ceil{12D\sqrt{M}\eps^{-3/2}}$.

If $H_D<H_M$, consider $i=\ceil{\log_2(D/D_-)}$ with
$D\leq B_i<2D$, and set $K:=\ceil{6B_i\sqrt{M}\eps^{-3/2}}\geq1$ for the analysis.
At visits $n=K,\ldots,3K-1$ to grid point $i$ ($i_k=i$, $n_k=n$),
$$
 \Delta_k=\frac{3B_i}{\eps n}
 \leq\frac{3B_i}{\eps(6B_i\sqrt{M}\eps^{-3/2})}
 =\frac{1}{2}\sqrt{\frac{\eps}{M}}.
$$
If no $\eps$-stationary point has yet been queried, \eqref{eq:small-radius-trial}
therefore gives acceptance and decrease greater than
$\eps \Delta_k/3=B_i/n$.  The total decrease from these visits exceeds
$$
 B_i\sum_{n=K}^{3K-1}\frac{1}{n}
 \geq B_i\int_K^{3K}\frac{dt}{t}
 =B_i\log3>B_i\geq D,
$$
which also yields contradiction. Then
$
T_\eps\bigl(A^{\mathrm{grid}},\cF(D,M,\infty)\bigr) \leq 1+H_D(3K-1)\leq3H_DK
$.

Choosing the smaller grid gives \eqref{eq:ratio-known-complexity}.
\end{proof}
As a result of the above complexity guarantees of $A^{\mathrm{grid}}$, we could provide an upper bound for the PoA in \cref{thm:ratio-known-target}.
\begin{proof}[Upper bound in \cref{thm:ratio-known-target}]
Condition \eqref{eq:ratio-known-regime} ensures
$L\geq23\sqrt{M\eps}$ for every $M\in\mathcal{W}$, therefore we can apply \cref{prop:benchmark}. By the definition of PoA~\eqref{eq:poa}, 
\eqref{eq:bounded-benchmark} and \eqref{eq:ratio-known-complexity} we conclude the proof.
\end{proof}

\subsubsection{Lower bound for PoA}
\label{sec:ratio-log-lower}
We now construct a hard instance for an arbitrary policy satisfying \cref{def:ratio-only}. The policy may depend on the problem dimension.
We first prove the lower bound assuming that the radius policies are the same
in every dimension. This simplifies the proof and makes the role of the
ratio history in $\ARO$ easier to see. \Cref{rem:ratio-dimension} extends
the argument to radius policies that depend on the dimension.

\paragraph{Proof outline.}
Fix $A\in\ARO$ and an integer $N\geq 1$. Suppose that $\rho_k=1$ for $k=0,\ldots,N-1$. Then \eqref{eq:ratio-radius-policy} determines the corresponding radius sequence as follows:
\begin{equation}
 \Delta_0=\Phi_0(\mathcal{V},\mathcal{W},L),\qquad
 \Delta_k=\Phi_k(\mathcal{V},\mathcal{W},L;
 \underbrace{1,\ldots,1}_{k\text{ entries}}),\qquad 1\leq k<N.
\label{eq:ratio-all-ones}
\end{equation}
We then construct a hard instance that realizes this ratio history, forcing $A$ to use the above radii $\Delta_k$.

Fix $\sigma\in(0,1]$. We classify the radii $\Delta_k$ as small or large according to whether they are below $\sigma$, and define the sum of the small radii by
\begin{equation}
 S_N(\sigma):=\sum_{k=0}^{N-1}\Delta_k\mathbf{1}_{\{\Delta_k<\sigma\}}.
\label{eq:ratio-small-mass}
\end{equation}
We construct the hard instance block by block, tailoring each block to
the prescribed small-radius trials within it. We choose and splice the quadratic pieces so that the small-radius
trials within each block make limited progress, controlled by
the sum of their radii. At the endpoint of each large-radius trial,
we introduce a new quadratic piece so that the gradient norm remains
above $\eps$ at all queried points.
To formalize this construction, we introduce the following block
decomposition.

We divide the first $N$ trials into blocks separated by large-radius trials. Let $r_0<\cdots<r_{p-2}$ denote the indices of the trials with $\Delta_k\ge\sigma$, allowing the list to be empty. Set $r_{-1}=-1$, $r_{p-1}=N$, and $\Delta_N=+\infty$ for convenience. For $0\leq j<p$, block $j$ consists of the small-radius trials $r_{j-1}<k<r_j$, followed by the large-radius trial $k=r_j$ if $j<p-1$. For each block $j$, define the sum of its small radii by
$$
 S_j:=\sum_{r_{j-1}<k<r_j}\Delta_k.$$
 By construction, the sum of the small radii over all blocks equals $S_N(\sigma)$, i.e.,
$\sum_{j=0}^{p-1}S_j=S_N(\sigma)$.

\paragraph{Quadratics for the blocks.}
We construct a quadratic function for each block, distinguishing the cases $S_j<\sigma/512$ and $S_j\ge\sigma/512$.
Let $(x,y)\in\R^p\times\R$, with
$e_0,\ldots,e_{p-1}$ the standard basis of $\R^p$.
Define the diagonal matrix
$H\in\R^{p\times p}$ by
\begin{equation}
 a_j:=\max\{32S_j,\sigma^2/32\},\qquad
 [H]_{jj}:=\begin{cases}
 2/a_j,&S_j<\sigma/512,\\
 1/\sigma,&S_j\geq\sigma/512.
 \end{cases}
 \label{rl-eq:stiffness}
\end{equation}
Set $Y_0=0$ and $w_{-1}\equiv0$.  Recursively define
\begin{equation}
\begin{gathered}
 b_j(y):=\begin{cases}
 2\bigl((y-Y_j)/\sigma-1\bigr)e_j,&S_j<\sigma/512,\\
 0,&S_j\geq\sigma/512,
 \end{cases}\\
 w_j(y):=w_{j-1}(Y_j)+\begin{cases}
 2a_j\bigl[((y-Y_j)/\sigma-1)^2-1\bigr],&S_j<\sigma/512,\\
 -2(y-Y_j)+(y-Y_j)^2/[4(S_j+\sigma)],&S_j\geq\sigma/512,
 \end{cases}\\
 Y_{j+1}:=Y_j+\begin{cases}
 \sigma,&S_j<\sigma/512,\\
 \min\{S_j+\Delta_{r_j},4(S_j+\sigma)\},&S_j\geq\sigma/512.
 \end{cases}
\end{gathered}
\label{eq:ratio-local-coefficients}
\end{equation}
Define the quadratic function $Q_j$ for block $j$ by 
\begin{equation}
 Q_j(x,y):=\tfrac{1}{2}x^THx+x^Tb_j(y)+w_j(y).
 \label{rl-eq:Q-and-nodes}
\end{equation}
We refer to the points $P_j:=(0,Y_j)$ as nodes.

We next examine the minimizers of the quadratic functions $Q_j$ and their relation to the nodes $P_{j+1}$.
For a block with $S_j<\sigma/512$, the active Hessian is
$$
 \nabla^2Q_j\big|_{([x]_j,y)}
 =2\begin{pmatrix}1/a_j&1/\sigma\\1/\sigma&2a_j/\sigma^2\end{pmatrix}.
$$
This block is positive definite, and all remaining diagonal entries are positive. 
Thus $Q_j$ has unique minimizer $P_{j+1}=(0,Y_j+\sigma)$.
For a block with $S_j\geq\sigma/512$, the cross term is $0$,
and its unique minimizer is $(0,Y_j+4(S_j+\sigma))$.

\paragraph{A smooth splice between the quadratics.}
To smoothly connect the quadratic functions using the auxiliary cutoff function $\beta$ defined in  \eqref{eq:explicit-smooth-cutoffs}, we first define auxiliary coefficient functions at both ends of the chain.
Set $b_{-1}(y):=b_0(0)$, $b_p(y):=0$, and
$w_p(y):=w_{p-1}(Y_p)$, and extend the definition \eqref{rl-eq:Q-and-nodes}  for $j=-1,p$.
For every $0\leq j\leq p$, set $\theta_j(y):=\beta(4(y-Y_j)/\sigma+2)$
and splice the coefficient functions on $[Y_j-\sigma/2,Y_j-\sigma/4]$ by
\begin{equation}
(b(y),w(y)):=(1-\theta_j(y))(b_{j-1}(y),w_{j-1}(y))
+\theta_j(y)(b_j(y),w_j(y)).
\label{rl-eq:piecewise-transition}
\end{equation}
The splice intervals are disjoint because $Y_{j+1}-Y_j\geq\sigma$. Outside these intervals we have
$$
(b(y),w(y)):=\begin{cases}
(b_{-1}(y),w_{-1}(y)),&y\leq Y_0-\sigma/2,\\
(b_j(y),w_j(y)),&Y_j-\sigma/4\leq y\leq Y_{j+1}-\sigma/2,\quad 0\leq j<p,\\
(b_p(y),w_p(y)),&y\geq Y_p-\sigma/4.
\end{cases}
$$

We also define
\begin{equation}
 \psi_\sigma(u):=\int_0^u\left[1-\beta(8|t|/\sigma-1)\right]dt.
 \label{rl-eq:psi-def}
\end{equation}
$\psi_\sigma(u)=u$ for $|u|\leq\sigma/8$. We define the following hard instance, which we will later rescale to establish the lower bound:
\begin{equation}
 F_\sigma(x,y):=\tfrac{1}{2}x^THx
       +\sum_{i=0}^{p-1}\psi_\sigma([x]_i)[b(y)]_i+w(y).
 \label{rl-eq:global-function}
\end{equation}
For $\|x\|_\infty\leq\sigma/8$, $F_\sigma = Q_j$ wherever
$(b,w)=(b_j,w_j)$, and on each splice interval,
$$
F_\sigma(x,y)=(1-\theta_j(y))Q_{j-1}(x,y)+\theta_j(y)Q_j(x,y),
\qquad Y_j-\sigma/2\leq y\leq Y_j-\sigma/4,\quad 0\leq j\leq p.
$$
\begin{figure}[!ht]
\centering
\begin{minipage}[t]{0.49\textwidth}
\centering
\includegraphics[width=\linewidth]{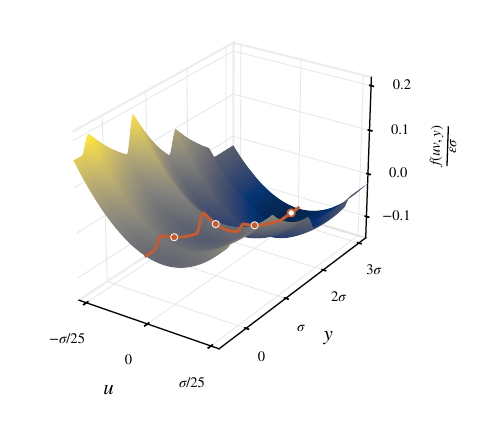}
\par\small (a) Quadratics for small-radius blocks
\end{minipage}\hfill
\begin{minipage}[t]{0.49\textwidth}
\centering
\includegraphics[width=\linewidth]{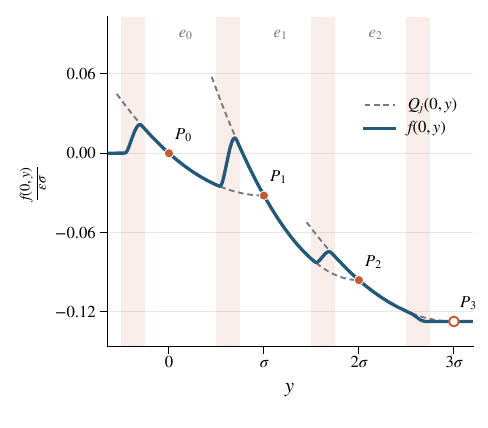}
\par\small (b) $y$-axis trace
\end{minipage}
\caption{Visualization of the scaled hard instance
$f(x,y)=2\eps\sigma F_{1/2}(x/(2\sigma),y/(2\sigma))$,
where $F_{1/2}$ in \eqref{rl-eq:global-function} is constructed with
radii $\Delta_k/(2\sigma)$. We take $\sigma=10^{-3}$,
$\eps=\sigma^2/c_2$, $[M_-,M_+]=[1,4]$, and
$[D_-,D_+]=[10\sigma^3,20\sigma^3]$.
$(\Delta_0,\ldots,\Delta_4)=\sigma(1/2000,1,1/1000,1,1/4000)$.
The left panel plots $f(uv,y)/(\eps\sigma)$, where
$v=(e_0+e_1+e_2)/\sqrt{3}$.
The right panel plots $f(0,y)/(\eps\sigma)$, with dashed quadratic functions
and shaded splice intervals; $e_j$ indicates the coordinate coupled to $y$.
Orange markers show the nodes $P_j$; the hollow node at $3\sigma$ is
used only for the final splice.}
\label{fig:ratio-only-hard-instance}
\end{figure}
 \cref{fig:ratio-only-hard-instance} illustrates a scaled example of this construction.

The next proposition bounds the initial gap and smoothness constants of $F_\sigma$.
\begin{proposition}
\label{prop:ratio-regularity}
With $c_2$ defined in \eqref{eq:ratio-cutoff-constant}, 
$F_\sigma \in \Clb(\R^{p+1})$, and satisfies
\begin{equation}
 D_{F_\sigma}\leq c_2
       \left[S_N(\sigma)+(N+1)\sigma^2+\sigma\right],\qquad
 L_2(F_\sigma)\leq c_2/\sigma^2,\qquad
 \|\nabla^2F_\sigma\|_{\sup}\leq2c_2/\sigma^2.
\label{eq:ratio-realization-bounds}
\end{equation}
\end{proposition}
\begin{proof}
See \Cref{app:ratio-realization}.
\end{proof}
The next lemma shows that $A$ follows the prescribed radius
sequence and reaches the nodes $P_j$ at the block transitions. It also
establishes a uniform lower bound on the gradient norms along the
resulting query sequence.
\begin{lemma}
\label{lem:ratio-realization}
Let $A\in\ARO$ with $\Delta_0,\ldots,\Delta_{N-1}$ being its first
$N$ radii on the all-$1$ ratio history.
The first $N$ trials on $F_\sigma$ defined in  \eqref{rl-eq:global-function} satisfy $\rho_k =1$.  For $0\leq j<p$ and $r_{j-1}<k\leq r_j$,
\begin{equation}\label{eq:trajectory-induction}
 \begin{cases}
 \displaystyle\|A[F_\sigma]_k-P_j\|
 \leq\sum_{i=r_{j-1}+1}^{k-1}\Delta_i,&S_j<\sigma/512,\\[2pt]
 \displaystyle A[F_\sigma]_k
 =\left(0,Y_j+\sum_{i=r_{j-1}+1}^{k-1}\Delta_i\right),&S_j\geq\sigma/512.
 \end{cases}
\end{equation}
Moreover, the query gradients satisfy
$
 \|\nabla F_\sigma(A[F_\sigma]_k)\|\geq\frac{3}{2}$ for $0\leq k\leq N.
$
\end{lemma}

\begin{proof}
We prove the claim by induction over $j$, starting with the trial steps on the local quadratic function $Q_0$. Initially $A[F_\sigma]_0=P_0=0$. If $S_0<\sigma/512$, the triangle inequality gives the first case
of \eqref{eq:trajectory-induction}. If $S_0\geq\sigma/512$, note $Q_0 = F_\sigma$ locally. Then each small-radius
trial step is $(0,\Delta_k)$, giving the second case.
In either case, these queries satisfy
$$
 Y_0-\sigma/4<y<Y_1-\sigma/2,\qquad
 |[x]_i|<\sigma/8\quad(0\leq i<p).
$$
On this region, $F_\sigma=Q_0$ by
\eqref{rl-eq:global-function}. Hence, every trial has ratio $1$, and the algorithm follows the prescribed radius schedule.

If $r_0<N$, we next verify $A[F_\sigma]_{r_0+1}=P_1$. For $S_0<\sigma/512$, since $P_1$ is the unique minimizer of $Q_0$, it suffices to verify that $\|P_1-A[F_\sigma]_{r_0}\|\leq \Delta_{r_0}$. Exact TR steps on $Q_0$ do not increase the distance to its minimizer $P_1$, so
$\|A[F_\sigma]_{r_0}-P_1\| \leq\|A[F_\sigma]_{0}-P_1\|= \sigma\leq\Delta_{r_0}$. Thus, the large-radius trial reaches $P_1$.
For $S_0\geq\sigma/512$, the next trial moves from $(0,Y_0+S_0)$ toward
the minimizer $(0,Y_0+4(S_0+\sigma))$ by distance
$\min\{\Delta_{r_0},3S_0+4\sigma\}$. Its endpoint is therefore $P_1$ by
\eqref{eq:ratio-local-coefficients}.
By \eqref{eq:ratio-local-coefficients},
$F_\sigma(P_1)=Q_1(P_1)=Q_0(P_1)$, so $\rho_{r_0}=1$ and this trial
is also accepted.

Now suppose $A[F_\sigma]_{r_{j-1}+1}=P_j$ and all preceding ratios
equal $1$. Repeating the argument for $Q_j$ proves
\eqref{eq:trajectory-induction} in block $j$, with every trial
accepted at ratio $1$. If $r_j<N$, the next trial reaches $P_{j+1}$, and
$F_\sigma(P_{j+1})=Q_{j+1}(P_{j+1})=Q_j(P_{j+1})$ again gives
$\rho_{r_j}=1$ and acceptance.
Hence $A[F_\sigma]_{r_j+1}=P_{j+1}$, completing the induction step.
In the last block, $r_j=N$, so no further large-radius transition is needed.

It remains to establish the gradient bound.
For $r_{j-1}<k\leq r_j$, write $(x,y):=A[F_\sigma]_k$.
By \eqref{eq:trajectory-induction} and $a_j\geq32S_j$,
$$
 \begin{cases}
 \displaystyle\frac{|[x]_j|}{a_j}\leq\frac{S_j}{a_j}\leq\frac{1}{32},
 \quad \frac{|y-Y_j|}{\sigma}\leq\frac{S_j}{\sigma}<\frac{1}{512},
 &S_j<\sigma/512,\\[4pt]
 x=0,\quad 0\leq y-Y_j\leq S_j,&S_j\geq\sigma/512.
 \end{cases}
$$
On the quadratic regions identified above, $F_\sigma=Q_j$.
Using \eqref{rl-eq:stiffness}--\eqref{eq:ratio-local-coefficients},
the $[x]_j$ and $y$ components, respectively, give
$$
 \|\nabla F_\sigma(x,y)\|\geq
 \begin{cases}
 2(1-1/32-1/512),&S_j<\sigma/512,\\[2pt]
 \displaystyle 2-\frac{S_j}{2(S_j+\sigma)},&S_j\geq\sigma/512.
 \end{cases}
$$
Therefore $\|\nabla F_\sigma(x,y)\|\geq \frac{3}{2}$ in both cases.
\end{proof}

\begin{proof}[Lower bound in \cref{thm:ratio-known-target}]
Now we specify the parameters in the hard instance $F_\sigma$ and scale it to prove the lower bound. 
Fix the uncertainty ranges and set
$$
m=1+\floor{\min\{\log_4\kappa_M,\log_2\kappa_D\}},\qquad
M_i=4^iM_-,\quad D_i=2^{-i}D_+,\quad 0\leq i<m.
$$
Each pair $(D_i,M_i)$ lies in $\mathcal{V}\times\mathcal{W}$ and satisfies $D_i\sqrt{M_i}=D_+\sqrt{M_-}$.
Fix $\eps$ satisfying \eqref{eq:ratio-known-regime}, set
$$
\sigma_i=\sqrt{\frac{c_2\eps}{M_i}},\qquad
N=\floor{\frac{mD_+\sqrt{M_-}\eps^{-3/2}}
{8c_2^{3/2}}}\geq 1.
$$
Fix any $A\in\ARO$ and form the radius sequence \eqref{eq:ratio-all-ones}. Since the scales $\sigma_i$ decrease geometrically, \cref{lem:ratio-averaging} guarantees an index $i$ such that $S_N(\sigma_i)\leq 2N\sigma_i/m$. Fix such an index and set $s_i:=m\sigma_i$. Construct $F_{1/m}$ using the radii $\Delta_0/s_i,\ldots,\Delta_{N-1}/s_i$, and define
\begin{equation}
 f(z):=\eps s_i F_{1/m}(z/s_i).
 \label{eq:ratio-scaled-instance}
\end{equation}
The choice $s_i=m\sigma_i$ ensures that the small-radius trials in the normalized construction correspond precisely to those with $\Delta_k<\sigma_i$.

We first verify that  $f\in\cF(D_i,M_i,L)$.
For the initial gap, we have
$$
D_f
=\eps s_iD_{F_{1/m}}
 \leq c_2\eps s_i
 \left[\frac{S_N(\sigma_i)}{s_i}+\frac{N+1}{m^2}+\frac{1}{m}\right]
=c_2\eps S_N(\sigma_i)
 +\frac{c_2(N+1)\eps\sigma_i}{m}
 +c_2\eps\sigma_i
 \leq\frac{5D_i}{8}.
$$
The first inequality follows from \cref{prop:ratio-regularity}:
since $\Delta_k/s_i<1/m$ is equivalent to $\Delta_k<\sigma_i$,
$$
 \sum_{k=0}^{N-1}\frac{\Delta_k}{s_i}
 \mathbf{1}_{\{\Delta_k/s_i<1/m\}}
 =\frac{S_N(\sigma_i)}{s_i}.
$$
The second equality in the gap estimate uses $s_i=m\sigma_i$.
The definitions of $N$ and $\sigma_i$, the first restriction in
\eqref{eq:ratio-known-regime}, and $D_i\sqrt{M_i}=D_+\sqrt{M_-}$ give
$
c_2N\eps\sigma_i\leq\frac{mD_i}{8},
c_2\eps\sigma_i\leq\frac{D_i}{8}.
$
Combining these bounds with $S_N(\sigma_i)\leq2N\sigma_i/m$
and $N+1\leq2N$ gives the final inequality.

For the Hessian Lipschitz constant, the chain rule gives
\begin{equation}
 \nabla f(z)=\eps\nabla F_{1/m}(z/s_i),\qquad
 \nabla^2f(z)=\frac{\eps}{s_i}\nabla^2F_{1/m}(z/s_i).
 \label{eq:ratio-derivative-scaling}
\end{equation}
Thus
$$
 \|\nabla^2f(z)-\nabla^2f(w)\|\leq\frac{\eps}{s_i}L_2(F_{1/m})
          \left\|\frac{z-w}{s_i}\right\|=\frac{\eps}{s_i^2}L_2(F_{1/m})\|z-w\|,
$$
and hence
$
 L_2(f)\leq\frac{\eps}{s_i^2}L_2(F_{1/m})
 \leq\frac{c_2\eps m^2}{s_i^2}
 =\frac{c_2\eps}{\sigma_i^2}=M_i.
$

In the case $L=1$, we have $m\leq2^{m-1}\leq\sqrt{\kappa_M}$, so the second
restriction in \eqref{eq:ratio-known-regime} gives
$$
\|\nabla^2f\|_{\sup}
=\frac{\eps}{s_i}\|\nabla^2F_{1/m}\|_{\sup}
\leq\frac{\eps}{s_i}\,2c_2m^2
=\frac{2c_2m\eps}{\sigma_i}
\leq2\sqrt{c_2\kappa_M M_+\eps}\leq1.
$$
Thus $f\in\cF(D_i,M_i,L)$.

By \cref{lem:ratio-scaling}, the query sequence of $A$ on $f$ is the scaled query sequence constructed in \cref{lem:ratio-realization}. Hence,
$\|\nabla f(A[f]_k)\|
=\eps\|\nabla F_{1/m}(A[f]_k/s_i)\|
\geq\frac{3\eps}{2}>\eps$ for $0\leq k\leq N$.
Hence $T_\eps(A,f)\geq N+2$.

By \eqref{eq:poa-hard-instances} and \cref{lem:known-upper} with $M_+=M_i$,
$$
\PoA_\eps(A,\cM(\mathcal{V},\mathcal{W},L);\Atwo)
\geq\frac{T_\eps(A,f)}{T_\eps(\Atwo,\cF(D_i,M_i,L))}\geq\frac{N+2}{2+6D_i\sqrt{M_i}\eps^{-3/2}}
\geq\frac{m}{64c_2^{3/2}},
$$
where the last inequality uses
$D_i\sqrt{M_i}\eps^{-3/2}\geq8c_2^{3/2}\geq1$
and the definition of $N$.
Since $m=\Theta(1+\min\{\log\kappa_M,\log\kappa_D\})$, the claimed lower bound follows.
\end{proof}

\subsection{Asymptotic PoA for a fixed algorithm}
\label{sec:ratio-cycling}
Unlike \cref{sec:ratio-known-target}, we now consider a single algorithm that must work for all target tolerances without knowing $\eps$. We show that the asymptotic PoA for $\ARO$ grows only logarithmically with the uncertainty ratios, whereas it is unbounded for $\ASBTR$.
\begin{theorem}
\label{thm:ratio-log-optimal}
For either $L\in\{1,\infty\}$ and every fixed pair of positive finite
uncertainty ranges,
\begin{equation}
 \inf_{A\in\ARO}\limsup_{\eps\downarrow0}
 \PoA_\eps(A,\cM(\mathcal{V},\mathcal{W},L);\Atwo)
 =\Theta(1+\log\kappa_M+\log\kappa_D).
 \label{eq:ratio-target-free-price}
\end{equation}
\end{theorem}
The upper and lower bounds are proved in
\Cref{sec:ratio-asymptotic-upper,sec:ratio-asymptotic-lower}, respectively.

\subsubsection{Upper bound for PoA}
\label{sec:ratio-asymptotic-upper}
We construct a grid for the possible values of $M/D$ using the uncertainty ranges. Specifically, set
\begin{equation}
 H:=1+\ceil{\log_4(\kappa_M\kappa_D)},\qquad
 \theta_i:=4^iM_-/D_+,\qquad 0\leq i<H.
 \label{eq:ratio-theta-grid}
\end{equation}
With this $H$, use the indices $i_k,n_k$ defined after \eqref{eq:ratio-grid-update}
and set
\begin{equation}
 \Delta_k:=(\theta_{i_k}n_k)^{-1/3}.
 \label{eq:ratio-cycling-schedule}
\end{equation}
Together with the acceptance rule in \eqref{eq:ratio-grid-update}, this
specifies one algorithm $A^{\mathrm{cyc}}\in\ARO$.

\begin{proof}[Upper bound in \cref{thm:ratio-log-optimal}]
Fix $D\in\mathcal{V}$, $M\in\mathcal{W}$, and $f\in\cF(D,M,L)$.
For the analysis, choose the smallest index $i$ such that $\theta_i\geq M/D$.
The grid endpoints and spacing give $0\leq i<H$ and
$M/D\leq\theta_i<4M/D$.  Set
$K:=\ceil{8D^{3/2}\sqrt{\theta_i}\eps^{-3/2}}\geq1$.
At each visit $n=K,\ldots,2K-1$ to this grid point ($i_k=i$, $n_k=n$),
$$
 \Delta_k=(\theta_i n)^{-1/3}
 \leq\frac{1}{2}\sqrt{\frac{\eps}{D\theta_i}}
 \leq\frac{1}{2}\sqrt{\frac{\eps}{M}}.
$$
If no $\eps$-stationary point has been queried, \eqref{eq:small-radius-trial}
gives acceptance and decrease greater than $\eps \Delta_k/3$.
The $K$ selected visits then decrease the objective by more than
$
 \frac{\eps K}{3}(2\theta_i K)^{-1/3}>D,
$
contradicting the initial gap bound. Thus, for every $\eps>0$, an $\eps$-stationary point must be queried within the first $H(2K-1)$ trials. Including the initial query, we obtain
\begin{equation}
 T_\eps(A^{\mathrm{cyc}},\cF(D,M,L))
 \leq1+H(2K-1)
 \leq1+H\bigl(1+32D\sqrt{M}\eps^{-3/2}\bigr).
 \label{eq:ratio-cycling-complexity}
\end{equation}
When the tolerance is small enough, dividing by \eqref{eq:bounded-benchmark} gives the PoA upper bound.
\end{proof}

\subsubsection{Lower bound for PoA}
\label{sec:ratio-asymptotic-lower}

\begin{proof}[Lower bound in \cref{thm:ratio-log-optimal}]
Fix the uncertainty ranges and an algorithm $A\in\ARO$, set
\begin{equation}
m=1+\floor{\log_8(\kappa_M\kappa_D)},\quad
\theta_i=8^iM_-/D_+, \quad
D_i=\max\{D_-,M_-/\theta_i\},\quad M_i=\theta_iD_i, \quad 0\leq i<m.
\label{eq:ratio-TF-parameter-pairs}
\end{equation}
The construction ensures that $M_i/D_i=\theta_i$, which increases linearly by a factor of $8$.
Since $M_-/D_+\leq\theta_i\leq M_+/D_-$, each pair $(D_i,M_i)$ lies in
$\mathcal{V}\times\mathcal{W}$.

Fix an integer $N\geq 1$ and form the radius sequence \eqref{eq:ratio-all-ones} for the first $N$ trials of $A$. We will choose the target tolerance as a function of $N$ below. For each $0\leq i<m$, define
\begin{equation}
\sigma_{i,N}=\left(\frac{mD_i}{8M_iN}\right)^{1/3},\qquad
\eps_{i,N}=\frac{M_i\sigma_{i,N}^2}{c_2}.
\label{eq:ratio-lower-parameters}
\end{equation}

Since $\sigma_{i+1,N}=\sigma_{i,N}/2$, \cref{lem:ratio-averaging} guarantees an index $i=i_N$ such that $S_N(\sigma_{i,N})\leq 2N\sigma_{i,N}/m$. Fix this index and set $s_{i,N}:=m\sigma_{i,N}$. Construct $F_{1/m}$ using the radii $\Delta_0/s_{i,N},\ldots,\Delta_{N-1}/s_{i,N}$, and define $f_N(z):=\eps_{i,N}s_{i,N}F_{1/m}(z/s_{i,N})$ as in \eqref{eq:ratio-scaled-instance}.

We first verify that  $f_N\in\cF(D_i,M_i,L)$ for all sufficiently large $N$.
For the initial gap, we have
$$
\frac{D_{f_N}}{D_i}
\leq\frac{c_2\eps_{i,N}}{D_i}
 \left[S_N(\sigma_{i,N})+\frac{(N+1)\sigma_{i,N}}{m}+\sigma_{i,N}\right]
\leq\frac{3}{8}+\frac{m+1}{8N}<1.
$$
The first inequality follows from \cref{prop:ratio-regularity} and scaling,
using $s_{i,N}=m\sigma_{i,N}$ and
$$
 \sum_{k=0}^{N-1}\frac{\Delta_k}{s_{i,N}}
 \mathbf{1}_{\{\Delta_k/s_{i,N}<1/m\}}
 =\frac{S_N(\sigma_{i,N})}{s_{i,N}}.
$$
The second inequality follows from the choice of $i$ above and $c_2N\eps_{i,N}\sigma_{i,N}=mD_i/8$. Since $m$ is fixed, the last inequality holds for all sufficiently large $N$.

Also, \eqref{eq:ratio-derivative-scaling} and \cref{prop:ratio-regularity} give
$$
L_2(f_N)
\leq\frac{c_2\eps_{i,N}m^2}{s_{i,N}^2}
=\frac{c_2\eps_{i,N}}{\sigma_{i,N}^2}=M_i.
$$
In the case $L=1$, the same bounds give
$$
\|\nabla^2f_N\|_{\sup}
\leq\frac{2c_2\eps_{i,N}m^2}{s_{i,N}}
=2mM_i\sigma_{i,N}\longrightarrow0,
$$
uniformly over $0\leq i<m$. Thus, $f_N\in\cF(D_i,M_i,L)$ for either $L=\{1,\infty\}$ and all
sufficiently large $N$. %

By \cref{lem:ratio-scaling}, the first $N+1$ queries of $A$ on $f_N$ correspond to the scaled queries constructed in \cref{lem:ratio-realization}. Hence,
$\|\nabla f_N(A[f_N]_k)\|
=\eps_{i,N}\|\nabla F_{1/m}(A[f_N]_k/s_{i,N})\|
\geq3\eps_{i,N}/2>\eps_{i,N}$ for
$0\leq k\leq N$, so $T_{\eps_{i,N}}(A,f_N)\geq N+2$.

From
\eqref{eq:poa-hard-instances} and \cref{lem:known-upper} with $M_+=M_i$,
\begingroup\small
\begin{equation*}
\PoA_{\eps_{i_N,N}}(A,\cM(\mathcal{V},\mathcal{W},L);\Atwo)
\geq\frac{T_{\eps_{i,N}}(A,f_N)}
{T_{\eps_{i,N}}(\Atwo,\cF(D_i,M_i,L))}
\geq\frac{N+2}{1+\ceil{6D_i\sqrt{M_i}\eps_{i,N}^{-3/2}}}
\geq\frac{N+2}{2+48c_2^{3/2}N/m},
\end{equation*}
\endgroup
where the last inequality uses $
D_i\sqrt{M_i}\eps_{i,N}^{-3/2}
=\frac{8c_2^{3/2}N}{m}$.
Since $m$ is fixed and $\eps_{i,N}\to0$ uniformly over $0\leq i<m$, we also have $\eps_{i_N,N}\to0$. Therefore, taking $N\to\infty$ along this sequence of target tolerances yields
$$
 \limsup_{\eps\downarrow0}
 \PoA_\eps(A,\cM(\mathcal{V},\mathcal{W},L);\Atwo)
 \geq\frac{m}{48c_2^{3/2}}.
$$
Since $A$ was arbitrary, the lower bound follows.
\end{proof}

\begin{remark}
\label{rem:ratio-dimension}
The lower bounds in \cref{thm:ratio-known-target,thm:ratio-log-optimal} remain valid when the radius policy depends on the dimension. Fix $N$ and consider function class with dimension $N+2$ when forming the radius sequence \eqref{eq:ratio-all-ones}. 

The construction of $F_\sigma$
in \eqref{rl-eq:global-function} uses $p+1\leq N+2$ coordinates. We
embed it into $\R^{N+2}$ by introducing an auxiliary variable $z\in\R^{N+1-p}$ and setting
$$
 \tilde{F}_\sigma(x,z,y)
 :=F_\sigma(x,y)+\frac{\|z\|^2}{2\sigma}.
$$
Every exact TR step from $z=0$ keeps $z=0$, so the $(x,y)$-queries and
ratios are those constructed in \cref{lem:ratio-realization}.
The added quadratic term does not change the initial gap or Hessian Lipschitz constant, and the Hessian-norm bound in \cref{prop:ratio-regularity} remains valid. Thus, the scaling argument in \cref{lem:ratio-scaling} and both lower-bound proofs apply.
\end{remark}

%% file: sections/conclusion.tex
\section{Conclusion and discussion}
\label{sec:cat-adaptivity}
The lower bounds in the preceding sections rule out consistent adaptivity
for both $\ASBTR$ and $\ARO$, since their price of adaptivity can grow with the uncertainty ratios. %
\begin{corollary}
\label{cor:no-consistent-adaptivity}
Neither $\ASBTR$ nor $\ARO$ admits a consistently adaptive method, even when the target tolerance is supplied and the Hessian is uniformly bounded.
\end{corollary}
\begin{proof}
\Cref{thm:native-separation} forces a multiplicative penalty
$\Omega(\sqrt{\kappa_M})$, even for algorithms chosen at each target tolerance.
By \cref{thm:ratio-known-target}, the required multiplicative factor is
$\Omega(1+\min\{\log\kappa_M,\log\kappa_D\})$.
\end{proof}

In contrast, the CAT method of \citet[Theorem~1]{hamad2022consistently} is consistently adaptive:
without knowing
$D$ or $M$, it achieves the optimal worst-case complexity up to a universal
constant factor and additive polylogarithmic terms.

It accepts every nonincreasing trial and uses
\begin{equation}
 \widehat{\rho}_k:=
 \frac{\ared_k}
 {\pred_k+\frac{\theta}{2}\norm{\nabla f(x_k+s_k)}\norm{s_k}}, \qquad  a_k=\mathbf{1}_{\{\ared_k\geq0\}},\qquad
 \Delta_{k+1}=\begin{cases}
 \omega\norm{s_k},&\widehat{\rho}_k\geq\beta,\\
 \norm{s_k}/\omega,&\widehat{\rho}_k<\beta,
 \end{cases}
\label{eq:cat-ratio}
\end{equation}
where $\theta,\beta\in (0,1)$ and $\omega>1$. The trial gradient and step length provide feedback beyond the conventional TR
ratio history, so CAT does not belong to $\ARO$.  Even when $\rho_k=1$,
the modified ratio can fall below $\beta$, giving
$\Delta_{k+1}=\norm{s_k}/\omega<\norm{s_k}$; hence CAT also falls outside
$\ASBTR$.  It therefore supplies a consistently adaptive comparison
outside the two policy restrictions we studied.

We study the price of adaptivity in a single run of a trust-region method.
Although doubling schedules~\cite[Section 2.3.1]{shalev2025online} and ``guess-and-check''~\cite[Section 4]{lan2026optimal} offer a way to try successive guesses for
the unknown problem parameters or the target tolerance, the second-order
methods of \citet{fang2026parameter} and \citet{hamad2022consistently} achieve
consistent adaptivity within a single run, without using these tricks.

Future work could extend the analysis to trust-region methods with
inexact subproblem solves and characterize the PoA for target tolerances
beyond the ranges in \eqref{eq:native-separation-regime} and
\eqref{eq:ratio-known-regime}.

%% file: sections/ai_usage.tex
\section*{Statement on AI Usage}

During the preparation of this manuscript, the authors used GPT-6.1 Astra
for language editing and for developing proofs of some of the
theoretical results. The authors reviewed and edited the AI-assisted
material and take full responsibility for the correctness of the
results, as well as the final content of the
manuscript.

%% file: appendices/content.tex
\input{appendices/smoothness_appendix}
\input{appendices/ratio_only_realization}

%% file: appendices/smoothness_appendix.tex
\section{Auxiliary results for Section~\ref*{sec:game}}
\label{sec:construction-smoothness}

We verify the smoothness, initial gap, and derivative bounds for
\eqref{eq:transcript-splice}, under the parameter conditions stated in
\Cref{prop:splice-regularity}. Throughout this section, write
$f:=f_{+,N,Y}$ and $t:=(y-Y)/\sigma$.
For $g\in C^3(\R^d)$, we use the norm
$\|\nabla^3g(x)\|:=\sup\{|\nabla^3g(x)[u,v,w]|:\|u\|=\|v\|=\|w\|=1\}$.

The auxiliary functions used in the construction are
\begin{equation}
\eta(t):=\begin{cases}e^{-1/t},&t>0,\\0,&t\leq0,\end{cases}
\qquad \beta(t):=\frac{\eta(t)}{\eta(t)+\eta(1-t)},\qquad
\zeta(t):=\beta\!\left(\frac{4(1-t^2)}{3}\right).
\label{eq:explicit-smooth-cutoffs}
\end{equation}
Note
\begin{equation}
\beta(0)=0,\qquad \beta(1)=1,\qquad
\beta^{(j)}(0)=\beta^{(j)}(1)=0\quad(j\geq1).
\label{eq:cutoff-endpoint-derivatives}
\end{equation}

\begin{lemma}
\label{lem:construction-gap}
The function $f$ belongs to $\Clb(\R^2)$ and satisfies
$D_f\leq D/8+4(N+2)\eps^2/B$.
\end{lemma}

\begin{proof}
Since $N$ is an integer and $t\mapsto W(t)+t$ is $1$-periodic,
$-N+W(t-N)=W(t)$. Hence
\begin{equation}
W_N(t)=
\begin{cases}
W(t),&t\leq N,\\
-N+(1-\beta(t-N))W(t-N),&N<t<N+1,\\
-N,&t\geq N+1.
\end{cases}
\label{eq:terminated-profile-piecewise}
\end{equation}
By \eqref{eq:cutoff-endpoint-derivatives}, the derivatives match at $t=N$ and $t=N+1$. The remaining functions in the construction of $f$ are smooth,
so $f\in C^\infty(\R^2)$.

To bound the gap, note
\begin{equation*}
    f=\underbrace{\frac{B}{2}x^2+2\eps\alpha(y)\Psi_\sigma(x)V(t)}_{R(x,y)}
    +\underbrace{(1-\alpha(y))Q(y)+\alpha(y)\left[Q(Y)+\frac{4\eps^2}{B}W_N(t)\right]}_{S(y)}.
\end{equation*}
Since $Y\geq\sigma$, from \eqref{eq:low-quadratic-witness}, we have $f(0,0)=Q(0)=D/8$. We claim that
\begin{align*}
D_f&=\frac{D}{8}-\inf_{x,y}(R(x,y)+S(y))
\leq\frac{D}{8}-\inf_{x,y}R(x,y)-\inf_y S(y)\\
&\leq\frac{D}{8}+\frac{2\eps^2}{B}\left(1+\frac{1}{2\pi}\right)^2
+\frac{4\eps^2}{B}\left(N+1+\frac{1}{2\pi}+\frac{1}{\pi^2}\right)\leq\frac{D}{8}+\frac{4(N+2)\eps^2}{B}.
\end{align*}
For $R$, use $|V|\leq1+1/(2\pi)$,
$0\leq\alpha\leq1$, and $|\Psi_\sigma(x)|\leq|x|$:
\[
R(x,y)\geq\frac{B}{2}x^2-2\eps\left(1+\frac{1}{2\pi}\right)|x|
\geq-\frac{2\eps^2}{B}\left(1+\frac{1}{2\pi}\right)^2.
\]
For $S$, the estimate $|W(t)+t|\leq1/(2\pi)+1/\pi^2$ and
\eqref{eq:terminated-profile-piecewise} give
$W_N\geq-N-1-1/(2\pi)-1/\pi^2$.
As $S$ is a convex combination and $Q\geq0$,
$S\geq-4(N+1+1/(2\pi)+1/\pi^2)\eps^2/B$.
Finally, the last inequality in the gap bound uses
$3/2+1/\pi+9/(8\pi^2)<2$.
\end{proof}

Put $\psi(t):=t\zeta(t)$ and define the numerical constant
\begin{equation}
c_1:=128\pi^2
\max_{1\leq j\leq3}
\left\{1,\|\beta^{(j)}\|_{\sup},\|\psi^{(j)}\|_{\sup}\right\}^2.
\label{eq:cutoff-constant}
\end{equation}
This constant is finite because these functions are continuous
and supported on compact sets.

\begin{lemma}
\label{lem:construction-smoothness}
The function $f$ satisfies
\begin{equation}
\|\nabla^2f\|_{\sup}
\leq B+c_1\left(\frac{2\eps}{\sigma}
                         +\frac{4\eps^2}{B\sigma^2}\right), \qquad
L_2(f)\leq c_1\left(\frac{2\eps}{\sigma^2}
                         +\frac{4\eps^2}{B\sigma^3}\right).
\label{eq:appendix-construction-smoothness}
\end{equation}
\end{lemma}

\begin{proof}
Expanding \eqref{eq:transcript-splice}, we write
\[
 f=\frac{B}{2}x^2
 +\underbrace{(1-\alpha(y))Q(y)+\alpha(y)Q(Y)}_{U(y)}
 +2\eps\underbrace{\alpha(y)\Psi_\sigma(x)V(t)}_{P(x,y)}
 +\frac{4\eps^2}{B}\underbrace{\alpha(y)W_N(t)}_{T(y)}.
\]
For $m=2,3$, we establish
\begin{equation}
\left\|\nabla^m\left(f-\frac{B}{2}x^2\right)\right\|_{\sup}
\leq\|U^{(m)}\|_{\sup}
+2\eps\|\nabla^m P\|_{\sup}
+\frac{4\eps^2}{B}\|T^{(m)}\|_{\sup}\leq c_1\left(
\frac{2\eps}{\sigma^{m-1}}+\frac{4\eps^2}{B\sigma^m}\right).
\label{eq:entrance-full-derivatives}
\end{equation}
We prove the second inequality by estimating the three terms separately.
By \eqref{eq:transcript-splice} and \eqref{eq:cutoff-constant},
\[
 \|\alpha^{(j)}\|_{\sup}
 \leq\sqrt{\frac{c_1}{128\pi^2}}\,\sigma^{-j}
 \leq\frac{c_1}{128\pi^2}\,\sigma^{-j},\qquad 0\leq j\leq3,
\]
where the last inequality uses $c_1\geq128\pi^2$.

For $U$, on $[Y-\sigma,Y]\subseteq[0,D/(8\eps)]$,
\[
 |Q(Y)-Q(y)|\leq2\eps\sigma,\qquad |Q'|\leq2\eps,\qquad
 Q''=\frac{16\eps^2}{D}\leq\frac{2\eps}{\sigma},\qquad Q'''=0.
\]
Leibniz's rule gives
\[
 U''=(1-\alpha)Q''-2\alpha'Q'+\alpha''(Q(Y)-Q), \qquad
 U'''=-3\alpha'Q''-3\alpha''Q'+\alpha'''(Q(Y)-Q).
\]
When $y\not \in[Y-\sigma,Y]$, $U$ equals either $Q(y)$ or $Q(Y)$.
The preceding estimates therefore give
\[
 \|U^{(m)}\|_{\sup}
 \leq\frac{7c_1}{128\pi^2}\frac{2\eps}{\sigma^{m-1}}
 \leq\frac{c_1}{8}\frac{2\eps}{\sigma^{m-1}},\qquad m=2,3.
\]

For $P$, use $\Psi_\sigma(x)=\sigma\psi(x/\sigma)$.
Since $|\psi|\leq1$, \eqref{eq:cutoff-constant} gives
$\|\psi^{(j)}\|_{\sup}\leq\sqrt{c_1/(128\pi^2)}$ for $0\leq j\leq3$.
Together with $\|V^{(j)}\|_{\sup}\leq4\pi^2$ for $0\leq j\leq3$,
Leibniz's rule gives
\[
 \|\nabla^mP\|_{\sup}
\leq\sum_{a+b+c=m}\frac{m!}{a!b!c!}
 \|\alpha^{(a)}\|_{\sup}\|\psi^{(b)}\|_{\sup}
 \|V^{(c)}\|_{\sup}\,\sigma^{1-b-c}
 \leq\frac{3^m c_1}{32\sigma^{m-1}}
 \leq\frac{7c_1}{8\sigma^{m-1}},\quad m=2,3.
\]

For $T$, \eqref{eq:transcript-splice} and
\eqref{eq:terminated-profile-piecewise} show that it is constant or equals
$W(t)$ when 
$y\not \in[Y-\sigma,Y]\cup [Y+N\sigma,Y+(N+1)\sigma]$.
On $[Y-\sigma,Y]$, $T(y)=\alpha(y)W(t)$ with $t\in[-1,0]$.
On $[Y+N\sigma,Y+(N+1)\sigma]$, $T(y)=-N+(1-\beta(t-N))W(t-N)$
with $t-N\in[0,1]$.
Using $\sup_{|t|\leq1}|W^{(j)}(t)|\leq5\pi^2$ for $0\leq j\leq3$,
with $\|W^{(j)}\|_{\sup} \leq 5\pi^2$ for $1\leq j\geq3$, Leibniz's rule and
\eqref{eq:cutoff-constant} give,
\[
 \|T^{(m)}\|_{\sup}
 \leq\frac{5\cdot2^m c_1}{128\sigma^m}
 \leq\frac{c_1}{\sigma^m},\qquad m=2,3.
\]

Substituting these estimates into
\eqref{eq:entrance-full-derivatives} proves its second inequality.
\end{proof}

%% file: appendices/ratio_only_realization.tex
\section{Auxiliary results for Section~\ref*{sec:ratio-adaptivity}}
\label{app:ratio-realization}
This appendix proves \cref{prop:ratio-regularity} for the function
\eqref{rl-eq:global-function}, together with the two technical 
lemmas used in analyzing the lower bounds.

Use the auxiliary function $\beta$ from
\eqref{eq:explicit-smooth-cutoffs} and the function $\psi_\sigma$ from
\eqref{rl-eq:psi-def}, and define
\begin{equation}
c_2:=2^{20}
\max_{1\leq r\leq3}
\left\{1,\|\beta^{(r)}\|_{\sup},
          \|\psi_1^{(r)}\|_{\sup}\right\}^2.
\label{eq:ratio-cutoff-constant}
\end{equation}
This is a finite absolute constant because the indicated derivatives
are continuous and supported on compact sets.

\begin{proof}[Proof of \cref{prop:ratio-regularity}]
By \eqref{rl-eq:psi-def},
\[
 \psi_\sigma'(u)=1-\beta(8|u|/\sigma-1),\qquad
 \psi_\sigma(u)=u\quad(|u|\leq\sigma/8).
\]
Thus $\psi_\sigma$ is smooth away from $0$ and linear near $0$.
By \eqref{eq:cutoff-endpoint-derivatives}, all derivatives of $b,w$
match their adjoining pieces at $Y_j-\sigma/2$ and $Y_j-\sigma/4$. Hence $F_\sigma\in C^\infty(\R^{p+1})$.

To bound the initial gap, write
\[
 F_\sigma(x,y)=\frac12x^THx
 +\underbrace{\sum_{i=0}^{p-1}\psi_\sigma([x]_i)[b(y)]_i}_{G(x,y)}+w(y).
\]
Since $F_\sigma(0)=0$, we have
\[
 D_{F_\sigma}
 =-\inf_{x,y}F_\sigma(x,y)\leq-w_p+2\sigma\leq4104S_N(\sigma)+\frac{(N+1)\sigma^2}{16}+2\sigma
 \leq c_2\left[S_N(\sigma)+(N+1)\sigma^2+\sigma\right].
\]
For the first inequality, \eqref{rl-eq:psi-def} gives
\[
 0\leq\psi_\sigma'\leq1,\qquad
 \psi_\sigma'(u)=0\quad(|u|\geq\sigma/4),\qquad
 |\psi_\sigma(u)|\leq\min\{|u|,\sigma/4\}.
\]
By \eqref{eq:ratio-local-coefficients} and the convex combinations in
\eqref{rl-eq:piecewise-transition}, at most two coordinates of $b(y)$
are nonzero and $\|b(y)\|\leq4$. Therefore,
$
 |G(x,y)|\leq\frac{\sigma}{2}\|b(y)\|\leq2\sigma.
$
The quadratic formulas in \eqref{eq:ratio-local-coefficients} also give
$
 w_j(y)\geq w_j(Y_{j+1})\geq w_p \ (0\leq j<p,\ y\leq Y_{j+1}).
$
Also, $w_{-1}\equiv0\geq w_p$.
The splices are convex combinations, so $w(y)\geq w_p$ for any $y$. Together with $H\succeq0$,
this proves $F_\sigma\geq w_p-2\sigma$.

For the second inequality, \eqref{eq:ratio-local-coefficients} gives
\[
 w_j(Y_j)-w_j(Y_{j+1})\leq
 \begin{cases}
 64S_j+\sigma^2/16,&S_j<\sigma/512,\\
 4104S_j,&S_j\geq\sigma/512.
 \end{cases}
\]
Here the first case uses $2a_j\leq64S_j+\sigma^2/16$ from
\eqref{rl-eq:stiffness}. In the second case,
$Y_{j+1}-Y_j\leq4(S_j+\sigma)$ bounds the function value decrease by $8(S_j+\sigma)$,
and $\sigma\leq512S_j$ gives $8(S_j+\sigma)\leq4104S_j$.
Since $w_j(Y_j)=w_{j-1}(Y_j)$, telescoping yields
\[
 -w_p=\sum_{j=0}^{p-1}\bigl[w_j(Y_j)-w_j(Y_{j+1})\bigr]
 \leq4104S_N(\sigma)+\frac{(N+1)\sigma^2}{16},
\]
using $p\leq N+1$ and $\sum_jS_j=S_N(\sigma)$.
The final inequality in the gap bound uses $c_2\geq2^{20}$.

For the derivative bounds, we establish, for $m=2,3$,
\begin{equation}
\begin{aligned}
 \|\nabla^m(G+w)\|_{\sup}
 &\leq\sum_{q=0}^m\binom mq\sup_{x,y}
 \sum_{i=0}^{p-1}\bigl|\psi_\sigma^{(q)}([x]_i)[b^{(m-q)}(y)]_i\bigr|
 +\|w^{(m)}\|_{\sup}\\
 &\leq
 \sum_{q=0}^m\binom mq\sup_{x,y}
 \left(\sum_{i:\,[b^{(m-q)}(y)]_i\ne0}
 |\psi_\sigma^{(q)}([x]_i)|^2\right)^{1/2}
 \|b^{(m-q)}(y)\|+\|w^{(m)}\|_{\sup}\\
 &\leq\sqrt2\sum_{q=0}^m\binom mq
 \|\psi_\sigma^{(q)}\|_{\sup}\|b^{(m-q)}\|_{\sup}
 +\|w^{(m)}\|_{\sup}.
\end{aligned}
 \label{eq:ratio-global-derivative-bound}
\end{equation}
The first inequality in \eqref{eq:ratio-global-derivative-bound} follows
from Leibniz's rule and the triangle inequality; the second follows from
Cauchy-Schwarz inequality. For the third inequality, each $b_j$ has at most one nonzero
coordinate, and the disjoint splice intervals combine only two terms; hence $b^{(m-q)}(y)$ has at most two nonzero coordinates.

For $\psi_\sigma$, from \eqref{rl-eq:psi-def}, by variable change we have $\psi_\sigma(x)=\sigma\psi_1(x/\sigma)$, then
\[
 \|\psi_\sigma^{(q)}\|_{\sup}
 =\sigma^{1-q}\|\psi_1^{(q)}\|_{\sup}
 \leq\frac{\sqrt{c_2}}{1024}\sigma^{1-q},\qquad 0\leq q\leq3.
\]
For $q\geq1$, the last inequality uses \eqref{eq:ratio-cutoff-constant};
for $q=0$, use the bound $\|\psi_1\|_{\sup}\leq1/4$ proved above.

For $b,w$, on $[Y_j-\sigma/2,Y_j-\sigma/4]$, note the definition of $\theta_j$ in \eqref{rl-eq:piecewise-transition}, we have
\[
 b=b_{j-1}+\theta_j\underbrace{(b_j-b_{j-1})}_{d_b},\qquad
 w=w_{j-1}+\theta_j\underbrace{(w_j-w_{j-1})}_{d_w}.
\]
For $i\in\{j-1,j\}$, by definition in
\eqref{eq:ratio-local-coefficients} give
\[
\begin{gathered}
 \|b_i'\|\leq2/\sigma,\qquad |w_i''|\leq1/(2\sigma),
 \qquad b_i''=w_i'''=0,\\
 \|d_b\|\leq4,\qquad \|d_b'\|\leq4/\sigma,\qquad d_b''=0,\qquad |d_w'|\leq8,\qquad |d_w''|\leq1/\sigma,\qquad d_w'''=0.
\end{gathered}
\]
For block with $S_i<\sigma/512$, these bounds use
$a_i\leq\sigma/16$, which follows from \eqref{rl-eq:stiffness}
and $\sigma\leq1$. Set $t=y-Y_j$, so $|t|\leq\sigma/2$.
For each $w_i$, $i\in\{j-1,j\}\cap\{0,\ldots,p-1\}$, if $S_i<\sigma/512$,
\eqref{eq:ratio-local-coefficients} and $a_i\leq\sigma/16$ give
\[
 |w_i(y)-w_i(Y_j)|
 \leq\frac{4a_i}{\sigma}|t|+\frac{2a_i}{\sigma^2}t^2
 \leq2|t|+\frac{t^2}{4\sigma}.
\]
If $S_i\geq\sigma/512$, the node update gives
$0\leq Y_j-Y_i\leq4(S_i+\sigma)$, and hence
\[
 |w_i(y)-w_i(Y_j)|
 \leq\left(2-\frac{Y_j-Y_i}{2(S_i+\sigma)}\right)|t|
 +\frac{t^2}{4(S_i+\sigma)}
 \leq2|t|+\frac{t^2}{4\sigma}.
\]
For $i\in\{-1,p\}$, $w_i$ is constant, so the same bound holds.
Using
$w_j(Y_j)=w_{j-1}(Y_j)$, we have
\[
 |d_w(y)|=\bigl|(w_j(y)-w_j(Y_j))-(w_{j-1}(y)-w_{j-1}(Y_j))\bigr|
 \leq4|t|+\frac{t^2}{2\sigma}
 \leq2\sigma+\frac{\sigma}{8}\leq4\sigma.
\]
By the definition of $\theta_j$ and \eqref{eq:ratio-cutoff-constant},
$
 \|\theta_j^{(q)}\|_{\sup}
 \leq\frac{4^q\sqrt{c_2}}{1024\sigma^q}$ for $1\leq q\leq3$.
Leibniz's rule and the bounds above, with $0\leq\theta_j\leq1$ and
$\sqrt{c_2}\geq1024$, give
\begingroup\small
\[
\begin{gathered}
 \|b'\|=\|b_{j-1}'+\theta_j'd_b+\theta_jd_b'\|\leq\tfrac{\sqrt{c_2}}{\sigma},\quad
 \|b''\|=\|\theta_j''d_b+2\theta_j'd_b'\|\leq\tfrac{\sqrt{c_2}}{\sigma^2},\quad
 \|b'''\|=\|\theta_j'''d_b+3\theta_j''d_b'\|\leq\tfrac{\sqrt{c_2}}{\sigma^3},\\
 |w''|=|w_{j-1}''+\theta_j''d_w+2\theta_j'd_w'+\theta_jd_w''|\leq\tfrac{\sqrt{c_2}}{\sigma},\quad
 |w'''|=|\theta_j'''d_w+3\theta_j''d_w'+3\theta_j'd_w''|\leq\tfrac{\sqrt{c_2}}{\sigma^2}.
\end{gathered}
\]
\endgroup
Together with
$\|b\|_{\sup}\leq4$, we conclude
\[
 \max_{0\leq q\leq3}\sigma^q\|b^{(q)}\|_{\sup}\leq\sqrt{c_2},\qquad
 \max_{2\leq q\leq3}\sigma^{q-1}\|w^{(q)}\|_{\sup}\leq\sqrt{c_2}.
\]
Outside the splice intervals, $(b,w)=(b_j,w_j)$,
so the same bounds follow.

Combining \eqref{eq:ratio-global-derivative-bound} with these bounds,
and using $\sum_{q=0}^m\binom mq=2^m$ and $\sqrt2\leq2$, gives
\[
 \|\nabla^m(G+w)\|_{\sup}
 \leq(2^{m-9}c_2+\sqrt{c_2})\sigma^{1-m}
 \leq c_2\sigma^{1-m}.
\]
The last inequality uses $m\leq3$ and $\sqrt{c_2}\geq1024$.

Finally, note $\|H\|\leq64/\sigma^2$ from \eqref{rl-eq:stiffness}.
Together with the preceding estimate and the triangle inequality, this
 gives $L_2(F_\sigma)\leq c_2/\sigma^2$ and
$\|\nabla^2F_\sigma\|_{\sup}\leq64/\sigma^2+c_2/\sigma
\leq2c_2/\sigma^2$, since $\sigma\leq1$ and $c_2\geq64$.
\end{proof}

\begin{lemma}
\label{lem:ratio-averaging}
Let $\sigma_i=2^{-i}\sigma_0$, $0\leq i<m$, with $\sigma_0>0$ and $m\geq1$ an integer, let $S_N(\sigma)$ be defined in \eqref{eq:ratio-small-mass}.  Then there exists $i$ such that
$S_N(\sigma_i)\leq2N\sigma_i/m$.
\end{lemma}
\begin{proof}
For any $\Delta_k$, the set $\{i:\sigma_i>\Delta_k\}$ is either empty or has the form
$\{0,\ldots,j\}$ for some $0\leq j<m$, since $\sigma_i$ decreases with $i$.
If the set is empty, the sum below is $0$. Otherwise,
$$
 \sum_{i=0}^{m-1}\frac{\Delta_k}{\sigma_i}
 \mathbf{1}_{\{\Delta_k<\sigma_i\}}
 =\frac{\Delta_k}{\sigma_j}\sum_{i=0}^{j}2^{i-j}<2,
$$
Summing over $k$ and interchanging the finite sums gives
$
 \sum_{i=0}^{m-1}\frac{S_N(\sigma_i)}{\sigma_i}\leq2N.
$
At least one of these $m$ terms is at most $2N/m$, proving the claim.
\end{proof}

\begin{lemma}
\label{lem:ratio-scaling}
Let $s>0$, and let $A,A'\in\ARO$ have prescribed radius prefixes
$(\Delta_k)_{k=0}^{N-1}$ and $(\Delta_k/s)_{k=0}^{N-1}$.
Construct $F_\sigma$ in \eqref{rl-eq:global-function} using the radii of
$A'$, and set $f(z):=\eps s F_\sigma(z/s)$. Then
$
 A[f]_k=s A'[F_\sigma]_k
$
and
$\|\nabla f(A[f]_k)\|=\eps\|\nabla F_\sigma(A'[F_\sigma]_k)\|\geq\frac{3\eps}{2}$ for $0\leq k\leq N.$
\end{lemma}
\begin{proof}
At corresponding iterates, the unique TR step for $f$ at $z$ with
radius $\Delta_k$ is $s$ times that for $F_\sigma$ at $z/s$ with radius
$\Delta_k/s$. The corresponding actual and predicted decreases for $f$
are $\eps s$ times those for $F_\sigma$.
The same induction as in \cref{lem:ratio-realization} proves
$
 A[f]_k=s A'[F_\sigma]_k.
$
The gradient bound follows from
$\nabla f(z)=\eps\nabla F_\sigma(z/s)$ and \cref{lem:ratio-realization}.
\end{proof}